\documentclass[11pt,reqno]{amsart}
\usepackage[a4paper,hmargin=28mm,vmargin=28mm]{geometry}
\usepackage[T1]{fontenc}
\usepackage{lmodern}
\usepackage[expansion=false]{microtype}
\usepackage{amsmath,amssymb,amsthm,mathtools}
\usepackage{enumitem}
\usepackage{tikz}
\usetikzlibrary{arrows.meta}
\usepackage[hidelinks]{hyperref}
\hypersetup{
  pdftitle={Virtual fibering obstructions and quasi-isometry classes in high dimensions},
  pdfauthor={Yifan Li, Jiming Ma, and Fangting Zheng},
  pdfsubject={Geometric group theory and topology of aspherical manifolds},
  pdfkeywords={virtual fibering, homology growth, hyperbolic groups, conformal dimension}
}
\definecolor{figink}{HTML}{172F42}
\definecolor{figblue}{HTML}{005E6A}
\definecolor{figred}{HTML}{953E25}
\tikzset{diagram/.style={font=\small,figink,line cap=round,line join=round,
   line width=.65pt,>={Stealth[length=4.6pt,width=4.1pt]}}}

\newtheorem{maintheorem}{Theorem}

\newtheorem{maincorollary}[maintheorem]{Corollary}

\newtheorem{theorem}{Theorem}[section]
\newtheorem{lemma}[theorem]{Lemma}
\newtheorem{proposition}[theorem]{Proposition}

\theoremstyle{remark}
\newtheorem{remark}[theorem]{Remark}

\newcommand{\R}{\mathbb{R}}
\newcommand{\Z}{\mathbb{Z}}
\newcommand{\Q}{\mathbb{Q}}
\newcommand{\F}{\mathbb{F}}
\newcommand{\FP}{\mathrm{FP}}
\newcommand{\typeF}{\mathrm{F}}
\newcommand{\CAT}{\mathrm{CAT}}

\DeclareMathOperator{\Int}{Int}

\DeclareMathOperator{\supp}{supp}
\DeclareMathOperator{\cdim}{cd}
\DeclareMathOperator{\lk}{lk}
\DeclareMathOperator{\st}{st}
\DeclareMathOperator{\ann}{ann}
\DeclareMathOperator{\Tor}{Tor}
\DeclareMathOperator{\coker}{coker}
\DeclareMathOperator{\hd}{hd}

\title[Virtual fibering obstructions and quasi-isometry classes]%
{Virtual fibering obstructions and\\quasi-isometry classes in high dimensions}
\author{Yifan Li}
\address{Mathematical Institute, University of Oxford,
Andrew Wiles Building, Woodstock Road, Oxford OX2 6GG, United Kingdom}
\email{yifan.li@kellogg.ox.ac.uk}
\author{Jiming Ma}
\address{School of Mathematical Sciences, Fudan University,
220 Handan Road, Shanghai 200433, China}
\email{majiming@fudan.edu.cn}
\author{Fangting Zheng}
\address{Xi'an Jiaotong-Liverpool University, 111 Ren'ai Road,
Suzhou Industrial Park, Suzhou 215123, China}
\email{Fangting.Zheng@xjtlu.edu.cn}

\date{December 31, 2026}
\subjclass[2020]{Primary 20F67, 57R55; Secondary 20F55, 20J05, 57M07}
\keywords{Virtual fibering, homology growth, word-hyperbolic groups,
$k$-large complexes, strict hyperbolization, conformal dimension}

\thanks{Jiming Ma was supported by NSFC No. 12671086. Fangting Zheng was supported by NSFC No. 12471067.}

\begin{document}

\begin{abstract}
In every odd dimension at least seven, we construct infinitely many
closed orientable smooth aspherical manifolds that do not virtually
fiber over the circle. Their fundamental groups are special,
word-hyperbolic, and pairwise non-quasi-isometric. The key step
answers a question of Avramidi, Okun, and Schreve on the top
cohomology of flag complexes without induced squares.
\end{abstract}

\maketitle

\section{Introduction}\label{sec:introduction}

By Agol's virtual fibering theorem~\cite[Theorem~9.2]{Agol}, every
closed hyperbolic three-manifold virtually fibers over the circle.
Avramidi, Okun, and Schreve~\cite[Theorem~C]{AOS} constructed
closed aspherical seven-manifolds that do not virtually fiber over
the circle and whose fundamental groups are special and word-hyperbolic.
We construct smooth examples in every odd dimension at least seven,
with infinitely many quasi-isometry classes of fundamental groups
in each dimension.

The obstruction comes from the growth of the two middle mod-$p$
Betti numbers in finite covers. The key step in dimension $2d+1$ is to
construct a flag $d$-complex without induced squares whose top
homology depends on the coefficient field. We do this by identifying
the links of well-separated vertices in an orientable pseudomanifold.

Throughout, \emph{virtually} means after passing to a connected
finite cover or a finite-index subgroup. By fibering over the circle
we mean admitting a fiber bundle projection onto $S^1$. A group is
\emph{special} if it is the fundamental group of a compact special
cube complex~\cite{HW}. A group $K$ has type $\FP_d(R)$ if the
trivial $RK$-module $R$ has a projective resolution finitely
generated through degree $d$. It has type $\typeF$ if it admits a
finite classifying space.

\begin{maintheorem}\label{manifold}
For every odd integer $n = 2d+1 \ge 7$, there exists a finite set of
primes $S_n$ with the following property. For every nonempty finite set
$P$ of odd primes disjoint from $S_n$, there exists a closed connected
orientable smooth aspherical $n$-manifold $M$ whose fundamental group is
special and word-hyperbolic, such that every connected finite cover
$M' \to M$ satisfies
\[
 b_d(M';\F_p) = b_{d+1}(M';\F_p) \ge \deg(M' \to M)
 \qquad \text{for all } p \in P.
\]
For every finite-index subgroup $H \le \pi_1 M$ and every epimorphism
$H \twoheadrightarrow \Z$, the kernel is not of type $\FP_d(\F_p)$ for
any $p \in P$. In particular, no such kernel is of type $\FP_d(\Z)$,
$\FP_\infty(\Z)$, or $\typeF$, and $M$ does not virtually fiber over
the circle.
\end{maintheorem}

One manifold works for all $p\in P$. In dimension nine the estimate
controls both $b_4$ and $b_5$. Even for fixed $n$ and $P$, the
conformal dimensions of the Gromov boundaries of these groups are
unbounded (Theorem~\ref{thm:qi}).

To see the obstruction, put $G=\pi_1M$, let $H=K\rtimes\Z$ have
finite index in $G$, and set $H_m=K\rtimes m\Z$. For $p\in P$,
\[
 m[G:H]\le b_d(H_m;\F_p)
 \le b_d(K;\F_p)+b_{d-1}(K;\F_p).
\]
The homology sequence of the extension gives the upper bound,
which would be finite and independent of $m$ if $K$ had type
$\FP_d(\F_p)$.

Nevertheless, $\pi_1M$ virtually \emph{fibers algebraically}, meaning
that some finite-index subgroup maps onto $\Z$ with finitely
generated kernel. For infinite finitely generated virtually RFRS groups,
Kielak~\cite[Theorem~5.3]{Kielak} characterized this property by
vanishing of the first $\ell^2$-Betti number. Here RFRS stands for
residually finite rationally solvable. For such groups of type
$\FP_j(k)$ over a field $k$, $j\ge1$, Fisher~\cite{Fisher} showed
that the kernel can be chosen of type $\FP_j(k)$ exactly when the
$\ell^2$-Betti numbers over $k$ vanish through degree $j$.

For our groups, Choi's vanishing results~\cite[Theorem~1.1 and
Proposition~4.5]{Choi} and the simultaneous criterion of Fisher,
Italiano, and Kielak~\cite[Theorem~5.7]{FIK} give a single
\emph{virtual epimorphism} onto $\Z$ whose kernel is a Poincar\'e
duality group over both $\Q$ and $\F_2$ (Corollary~\ref{corr:fields}).
Our main results are independent of these two preprints.

\subsection{Top homology of flag complexes}

A complex is \emph{flag} if every clique spans a simplex, and
\emph{$k$-large} if it is flag and has no induced cycles of lengths
$4,\ldots,k-1$. We say \emph{globally} to include essential cycles.
For $k=5$ this is the flag-no-square condition.

For an odd prime $p$, the Moore space $S^2\cup_p D^3$ used
in~\cite{AOS} is homotopy equivalent to the suspension of the
$p$-fold dunce hat $X_p=S^1\cup_p D^2$. Triangulations of $X_p$
also occur as nerves of Coxeter groups with Pontryagin-surface
boundaries~\cite[\S2.3.2]{DLMR}, \cite[Propositions~2.1 and~2.2]{MYZ}.
For $d\ge2$, $\Sigma^{d-2}X_p\simeq S^{d-1}\cup_p D^d$ has zero
top homology over $\F_2$ and nonzero top homology over $\F_p$.

The two suspension vertices and any two nonadjacent vertices
of the original complex span an induced square in a simplicial
suspension. In dimension three, Przytycki and
\'Swi\k{a}tkowski~\cite[Corollary~2.14]{PS} provide a flag-no-square
triangulation of the Moore space. In dimension four, even the
sphere admits no such triangulation~\cite[Remark~10]{AOS}.
Avramidi, Okun, and Schreve~\cite[Question~1.2]{AOS} asked whether,
for $d>3$, there is a finite flag-no-square $d$-complex $L$ with
\[
                 H_d(L;\F_2)=0,\qquad H_d(L;\F_p)\ne0
\]
for an odd prime $p$. We give an affirmative answer for every odd prime.

\begin{maintheorem}\label{mainseed}
For all integers $d \ge 2$, $r \ge 2$, and $k_0 \ge 7$, there exists a
finite connected $d$-dimensional globally $k_0$-large simplicial complex
$L = L_{d,r}$ (depending also on~$k_0$) such that, for every commutative
unital ring~$R$,
\[
 H_d(L;R) \cong \ann_R(r) = \{a \in R : ra = 0\}.
\]
Moreover,
\[
 H_d(L;\Z) = 0, \qquad
 \Tor H_{d-1}(L;\Z) \cong H^d(L;\Z) \cong \Z/r.
\]
The complex $L$ is aspherical, and its fundamental group is torsion-free,
word-hyperbolic, and of integral cohomological dimension~$d$.
\end{maintheorem}

Taking $r=p$ gives $H_d(L;\Q)=0$ and $H_d(L;\F_p)\cong\F_p$
for every prime $p$, including two, answering the question in
\cite[Remark~10]{AOS}.
For any nonempty finite set $P$ of odd primes, taking
$r=\prod_{p\in P}p$ answers Question~1.2 simultaneously for all
$p\in P$. The exceptional primes in Theorem~\ref{manifold} enter
only in the passage to closed manifolds.

\begin{maincorollary}\label{prescribe}
For every integer $d \ge 2$, every finite abelian group~$T$, and every
$k_0 \ge 7$, there exists a finite connected aspherical $d$-dimensional
globally $k_0$-large simplicial complex $L$ such that
\[
 H_d(L;\Z) = 0, \qquad
 \Tor H_{d-1}(L;\Z) \cong H^d(L;\Z) \cong T.
\]
Its fundamental group is torsion-free and word-hyperbolic. If $T \ne 0$,
its integral cohomological dimension is~$d$.
\end{maincorollary}

We need field dependence in top degree. The orientable
flag-no-square pseudomanifolds of Januszkiewicz and
\'Swi\k{a}tkowski~\cite[\S6]{JS03} have nonzero top homology
over every field. Avramidi, Okun, and Schreve~\cite[Theorem~5.4]{AOS}
obtained coefficient-dependent homology growth in arbitrarily high
degrees by iterating Osajda's simplicial thickening, which preserves
local $5$-largeness~\cite[Lemma~3.2]{Osajda}. The $2^s$ vertices
of an embedded $s$-cube span a simplex of dimension
$2^s-1$ in the thickening, so the relevant class can lie far below
the top dimension of the nerve.

Newman~\cite{Newman} constructed small simplicial complexes with
prescribed torsion. For $d\ge3$, Leary's metric Kan--Thurston
theorem~\cite{Leary} applied to Moore spaces gives $d$-dimensional
aspherical realizations of the homology in Corollary~\ref{prescribe}.
Our complexes are also globally $k_0$-large for any prescribed $k_0\ge7$.

\subsection{Identifying links}

In a finite orientable $k$-large pseudomanifold $X$ of Januszkiewicz
and \'Swi\k{a}tkowski~\cite{JS}, we mark $r$ well-separated vertices
on a shortest essential edge loop. One orbit of the orientation-preserving
subgroup meets every chamber. We replace each marked vertex by a
vertex in this orbit at distance at most one, delete the open stars
of the resulting vertices, and identify their links with a single copy $B$.

The identifications have two effects. First, if $a$ is the part
of the fundamental cycle left after deletion and $q$ is the
quotient map, then
\[
  \partial a=\beta_1+\cdots+\beta_r,\qquad
  \partial q_\#a=r\beta ,
\]
where $\beta$ is the common image of the oriented link cycles
$\beta_i$. Since $\dim B=d-1$, reading the coefficient of a facet
oriented by $\beta$ gives a left inverse to $R\to H_{d-1}(B;R)$,
$c\mapsto c[\beta]$. Thus the connecting map for $(L,B)$ has
kernel $\ann_R(r)$.

Second, the identification creates no induced cycles of lengths
$4,\ldots,k_0-1$. A short path outside the common
link cannot lift to a path joining distinct links. If a short
induced cycle makes several excursions outside $B$, closing one
lifted excursion through a deleted vertex produces an induced
cycle in $X$ of no greater length.

A related operation is the star-handle construction of
Kalmanovich, Nevo, and Sorcar~\cite[Definition~1.5 and Lemma~1.6
in the preprint]{KNS}. In their orientable four-dimensional
application they identify two links by an orientation-reversing
map. Our identifications preserve the induced orientations, so
the boundary terms add. For $r>2$ each facet of $B$ lies in $r$
chambers, giving branching in codimension one.

\subsection{From the complex to a closed manifold}

In the construction of~\cite{AOS}, the two fields serve different
purposes. For $d\ge3$, the condition $H_d(L;\F_2)=0$ gives a PL
embedding of the octahedralization of $L$ in $S^{2d}$~\cite{ADOS}, leading
to a $(2d+1)$-dimensional thickening for a finite-index subgroup
of a graph product of finite groups. The flag-no-square condition
ensures word-hyperbolicity. The condition $H_d(L;\F_p)\ne0$ gives positive
homology growth in degree $d+1$ for large vertex groups. The
hyperbolic reflection group construction of~\cite{AOS}, which we
call the \emph{AOS closure}, carries this growth to a closed
manifold outside a finite set of primes.

We construct the thickening in a smooth Coxeter manifold and compactify its end
by Siebenmann's theorem~\cite{Sie}. We keep the Charney--Davis
piece fixed to retain the exceptional set of \cite[Theorem~E]{AOS}.
To realize the closure as a regular level, we smooth each angular
coordinate on a scale proportional to its value, then make it flat
at zero. This preserves the faces and the reflection action.
A collar isotopy restores the attaching maps.

Cashen, Dani, Schreve, and Stark~\cite[Theorem~3.1]{CDSS} used
induced cycles and Bourdon buildings to distinguish quasi-isometry
classes of hyperbolic Coxeter groups. Italiano, Migliorini, and
Ng~\cite[Theorem~B and Remark~5.1]{IMN} did so for algebraically
fibered hyperbolic groups. Ma~\cite[Theorem~1.3]{Ma}
constructed aspherical four-manifolds whose fundamental groups have
homeomorphic Gromov boundaries with unbounded conformal dimensions.
Here we fix $L$ and vary the common order $m$ of the vertex groups.
Via the retraction onto the thickening, a fixed induced cycle gives
a lower bound of order $\log m$ on the boundary conformal dimension
of the closed manifold group, while the fibering obstruction persists.

\subsection{Scope of the results}

In every odd dimension at least seven, Avramidi, Okun, and
Schreve~\cite{AOS21} constructed closed locally $\CAT(0)$ manifolds
that do not virtually fiber. Hughes, Leary, and
L\"uck~\cite[Theorem~5.5]{HLL} constructed smooth aspherical
examples in every dimension at least three. Both families have
fundamental groups containing $\Z^2$. For each odd prime $p$,
\cite[Theorem~C]{AOS} gives a word-hyperbolic example with positive
lower $\F_p$-homology growth in some degree, in dimension five or
seven. For all sufficiently large $p$ one can take dimension seven.

The groups in Theorem~\ref{manifold} can be chosen with boundary
conformal dimension greater than $n-1$, ruling out quasi-isometry
to $\mathbb H^n$ (Section~\ref{sec:application}).
Kielak's conjecture~\cite[Conjecture~4.11]{KielakICM} concerns
virtual fibering of complete odd-dimensional finite-volume real hyperbolic
manifolds with RFRS fundamental group. In this setting, even for
virtually RFRS groups, Chen~\cite[Theorem~1.1]{Chen} proved
vanishing of all $\ell^2$-Betti numbers over every field.
Cusped hyperbolic manifolds that fiber smoothly include the
five-dimensional examples of Italiano, Martelli, and
Migliorini~\cite[Theorem~1]{IMM} and Guo's infinitely many pairwise
incommensurable seven-manifolds~\cite[Theorem~A]{Guo}.
Their cusp groups contain $\Z^2$.

In dimension three, geometrization~\cite{AFW} and Agol's theorem
give virtual fibering for every closed orientable aspherical
manifold with word-hyperbolic fundamental group. In dimension five,
Theorem~\ref{mainseed} applies with $d=2$, but the embedding theorem
of~\cite{ADOS} requires codimension at least three. Vanishing of $H_2(L;\F_2)$
alone does not guarantee a PL embedding of the octahedralization
in $S^4$. Moreover, a compact connected orientable aspherical
five-manifold whose nonempty connected boundary induces a $\pi_1$-isomorphism
has vanishing third homology in every connected finite cover
(Remark~\ref{sc:rem:dim5}).

We prove Theorem~\ref{mainseed} and Corollary~\ref{prescribe} in
Section~\ref{sec:seed}, construct the manifolds in
Sections~\ref{sec:thickening}--\ref{sec:closure}, and prove
Theorems~\ref{manifold} and~\ref{thm:qi} in Section~\ref{sec:application}
and Corollary~\ref{corr:fields} in Section~\ref{sec:fields}.

\section{Large complexes with prescribed torsion in top cohomology}\label{sec:seed}

All simplicial complexes in this section are finite. Distances between
vertices are measured in the edge-path metric on the $1$-skeleton. The
\emph{antistar} obtained by deleting a set of vertices is the full
subcomplex spanned by the remaining vertices. All homology coefficients
are untwisted.

\subsection{Separated link identification and global largeness}\label{sec:gluing}

For a vertex $v$, we write $\lk_X(v)$ and $\st_X(v)$ for its link
and closed star, respectively.

\begin{lemma}\label{glue}
Let $X$ be a finite flag-no-square simplicial complex. Let
$v_1,\ldots,v_r$ be vertices of $X$ with pairwise graph distances at
least~$6$, and suppose that simplicial isomorphisms
$\phi_i \colon B_i = \lk_X(v_i) \to B$ to a fixed simplicial complex~$B$
are given. Let $A$ be the antistar obtained by deleting $v_1,\ldots,v_r$,
and let $L$ be the quotient obtained by identifying each $B_i \subset A$
with $B$ via~$\phi_i$. Then $L$ is a flag simplicial complex of the same
dimension as~$A$, no simplex is collapsed, and the quotient map restricts
to a simplicial isomorphism $B_i \to B$ for each~$i$.
\end{lemma}

\begin{proof}
Write $C=\coprod_i B_i$. A vertex of $A$ outside $C$ is called
\emph{exterior}, and we call $v_1,\ldots,v_r$ the \emph{centers}.
The distance bound on the centers has four consequences:
\begin{enumerate}[label=(\alph*),leftmargin=*]
\item The subcomplexes $B_1,\ldots,B_r$ are pairwise disjoint, and no
edge of $A$ joins a vertex of $B_i$ to a vertex of $B_j$ for $i \ne j$
(otherwise $d_{X^{(1)}}(v_i,v_j) \le 3$).
\item Each exterior vertex $x$ is adjacent to at most one $B_i$
(otherwise there is a path of length~$4$ between two centers).
\item The neighbors of an exterior vertex $x$ in a given $B_i$ form a
clique. Two nonadjacent neighbors $a,b \in B_i$ would produce the induced
$4$-cycle $v_i,a,x,b$ in~$X$.
\item If adjacent exterior vertices $x$ and $y$ are adjacent to $B_i$
and $B_j$, respectively, then $i = j$ (otherwise there is a path of
length~$5$ between $v_i$ and~$v_j$).
\end{enumerate}

By~(a), every simplex of $A$ meets at most one~$B_i$, and no
identifications occur within a single~$B_i$. In particular, no simplex is
collapsed. If two simplices of $A$ containing exterior vertices acquire
the same vertex set in the quotient, their exterior vertices agree.
By~(b), any boundary vertices they contain must lie in the same~$B_i$ and
hence also agree. Thus every simplex containing an exterior vertex has a
unique lift to~$A$, while simplices in $B$ correspond precisely to the
identified boundary simplices. Because every point of $|A|$ lies in the
interior of a unique minimal supporting simplex, the topological pushout
maps continuously and bijectively to the geometric realization of the
abstract simplicial quotient~$L$. Since the source is compact and the
target is Hausdorff, this map is a homeomorphism. Hence $L$ is a
simplicial complex of the same dimension as~$A$, and each $B_i \to B$ is
a simplicial isomorphism.

To verify flagness, let $K$ be a clique in $L^{(1)}$. If $K$ lies
entirely in $B$ or entirely in the exterior vertices, it fills because
$B_1$ and $A$ are full subcomplexes of the flag complex~$X$. If $K$
contains both boundary and exterior vertices, then by~(b) and~(d) all
exterior vertices in $K$ are adjacent to the same~$B_i$, and every edge
between an exterior vertex and a boundary vertex of $K$ lifts uniquely to
an edge between that exterior vertex and $B_i$. Since $B_i \to B$ is an
isomorphism and edges between exterior vertices are unchanged, $K$ lifts
to a clique in $A$ and therefore spans a simplex in~$L$.
\end{proof}

In a flag complex every simplex link is a full subcomplex. Hence global
$k_0$-largeness implies local $k_0$-largeness. The next proposition
establishes global $k_0$-largeness directly (the case $k_0 = 5$
corresponds to the flag-no-square property under separation at
least~$7$).

\begin{proposition}\label{globalglue}
Let $5 \le k_0 \le \kappa$ be integers, and let $X$ be a finite
$\kappa$-large simplicial complex. Suppose that $v_1,\ldots,v_r$ are
vertices of $X$ satisfying
\[
 d_{X^{(1)}}(v_i,v_j) \ge \delta \coloneqq k_0 + 2 \qquad (i \ne j),
\]
and that simplicial isomorphisms
$\phi_i \colon B_i = \lk_X(v_i) \to B$ have been chosen. Then the
quotient $L$ obtained from the antistar $A$ by identifying each
$B_i \subset A$ with $B$ via $\phi_i$ is a globally $k_0$-large
simplicial complex of the same dimension as~$A$.
\end{proposition}

\begin{figure}[htbp]
\centering
\begin{tikzpicture}[diagram]
  \foreach \dx in {0,4.65,9.3} {
    \begin{scope}[xshift=\dx cm]
      \draw[figblue,line width=1.05pt] (0,0) to[out=42,in=138] (2.9,0);
      \fill (0,0) circle (1.8pt);
      \fill (2.9,0) circle (1.8pt);
    \end{scope}
  }
  \draw (0,0) to[out=-42,in=-138] (2.9,0);
  \node[left] at (0,0) {$a$};
  \node[right] at (2.9,0) {$b$};
  \node[above,figblue] at (1.45,.56) {$P$};
  \node[below] at (1.45,-.57) {$P'$};
  \foreach \dx/\m in {4.65/j,9.3/i} {
    \begin{scope}[xshift=\dx cm]
      \node[above,figblue] at (1.45,.56) {$\widetilde P$};
      \node[left] at (0,0) {$a_i$};
      \node[right] at (2.9,0) {$b_{\m}$};
    \end{scope}
  }
  \draw[dashed] (4.65,0) -- (5.1,-.7) (7.55,0) -- (7.1,-.7);
  \fill (5.1,-.7) circle (1.65pt) node[below] {$v_i$};
  \fill (7.1,-.7) circle (1.65pt) node[below] {$v_j$};
  \draw[dashed] (9.3,0) -- (10.75,-.7) -- (12.2,0);
  \fill (10.75,-.7) circle (1.65pt) node[below] {$v_i$};
  \node at (1.45,-1.64) {$\ell=|P|+|P'|$};
  \node at (6.1,-1.64) {$d(v_i,v_j)\le |P|+2$};
  \node at (10.75,-1.64) {$\kappa\le |P|+2\le\ell$};
\end{tikzpicture}
\caption{An excursion $P$ and the two cases for the endpoints of
its unique lift. Each dashed segment is one edge. In the middle
case the centers would be too close. On the right the complementary
path $P'$ contains another excursion, so closing $\widetilde P$
through $v_i$ gives an induced circuit of length at most $\ell$.}
\label{fig:excursion}
\end{figure}
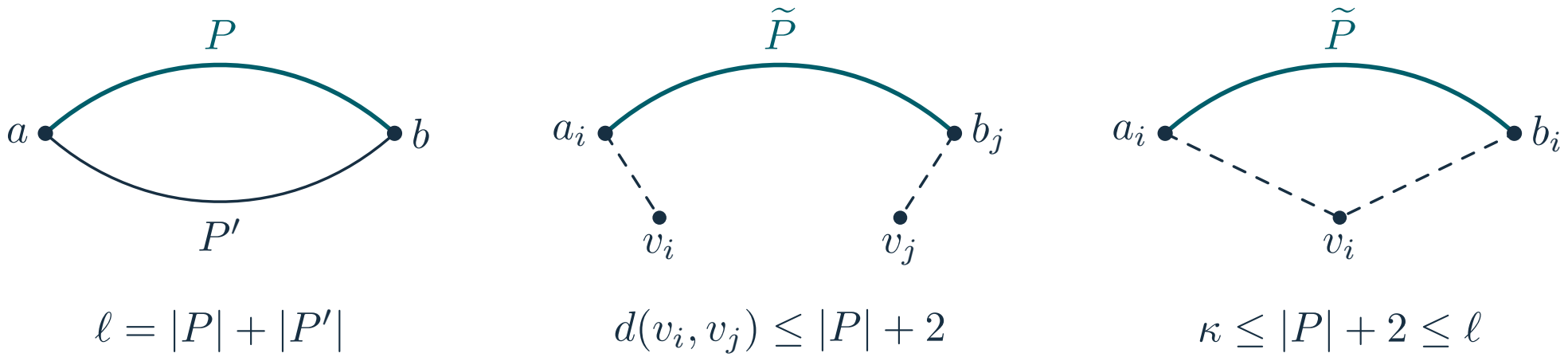

\begin{proof}
Since $\delta \ge 7$, Lemma~\ref{glue} shows that $L$ is a flag
simplicial complex of the same dimension as~$A$, with each $B_i \to B$ a
simplicial isomorphism and every simplex containing an exterior vertex
lifting uniquely to~$A$.

Suppose for contradiction that $\gamma$ is an induced circuit in $L$ of
length $\ell$ with $4 \le \ell < k_0$. If $\gamma$ has no vertices
in~$B$, then $\gamma$ is an induced circuit in $A \subset X$. If all
vertices of $\gamma$ lie in~$B$, then $\gamma$ lifts to an induced
circuit in $B_1 \subset X$. Both cases contradict the $\kappa$-largeness
of~$X$.

Suppose next that $\gamma$ has exactly one vertex $b \in B$, and write
$\gamma = (b, x_1, \ldots, x_{\ell-1}, b)$ with all $x_m$ exterior. Its
first and last edges lift uniquely to edges $b_i x_1$ and
$x_{\ell-1} b_j$ in $A$, where $b_i = \phi_i^{-1}(b)$ and
$b_j = \phi_j^{-1}(b)$. If $i \ne j$, then
\[
 v_i, b_i, x_1, \ldots, x_{\ell-1}, b_j, v_j
\]
is a path in $X^{(1)}$ of length $\ell + 2 < k_0 + 2 = \delta$,
contradicting the separation hypothesis. If $i = j$, then $\gamma$ lifts
to a circuit in~$A$ with no two vertices identified by the quotient map.
Any chord in~$A$ would project to a chord in~$L$, so the lift is an
induced $\ell$-circuit in~$X$, again contradicting $\kappa$-largeness.

It remains to consider the case where $\gamma$ has at least two vertices
in~$B$ and at least one exterior vertex. Each maximal nonempty run of
consecutive exterior vertices of $\gamma$, together with the boundary
vertex at either end, determines a subpath $P$ called an
\emph{excursion}. Its endpoints $a,b$ lie in~$B$ and its edge length is $|P|\ge 2$.
Figure~\ref{fig:excursion} shows the two possible placements of its lift in~$X$.
The first and last edges of $P$ determine unique lifts
$a_i \in B_i$ and $b_j \in B_j$ of its endpoints. If $i \ne j$, then
prepending $v_i a_i$ and appending $b_j v_j$ to the lift of $P$ gives a
path in $X^{(1)}$ of length $|P| + 2 \le \ell + 2 < \delta$, which is
impossible. Thus the endpoints of each excursion lift into a common~$B_i$
(the index $i$ may vary with the excursion).

If $\gamma$ contains only one excursion~$P$, then the complementary
subpath of $\gamma$ lies entirely in~$B$ and therefore lifts into the
same~$B_i$ (this holds whether or not the endpoints of $P$ are adjacent
in~$B$). Consequently, $\gamma$ lifts to an induced $\ell$-circuit in
$A \subset X$, a contradiction.

Finally, suppose that $\gamma$ contains at least two excursions. Let $P$
be any excursion, with endpoints $a, b \in B$ lifting to $a_i, b_i \in B_i$.
The endpoints $a$ and $b$ are distinct. Otherwise $P$ itself would form
the entire circuit $\gamma$, contradicting that $\gamma$ meets $B$ in at
least two vertices. Moreover, both $P$ and its complementary subpath in
$\gamma$ (which contains another excursion) have length at least~$2$, so
$a$ and $b$ are nonadjacent in~$L$ (hence $a_i$ and $b_i$ are
nonadjacent in~$B_i$). The lift of $P$ together with the edges $b_i v_i$
and $v_i a_i$ therefore forms an induced circuit in~$X$. The lifted path
has no chords (any chord in $A$ would project to a chord of~$\gamma$),
its endpoints $a_i,b_i$ are nonadjacent, and $v_i$ has no neighbors
among the internal exterior vertices since all neighbors of $v_i$ lie in
$B_i$. Write $P'$ for the complementary path in $L$
(Figure~\ref{fig:excursion}). As $|P'|\ge 2$, closing
$\widetilde P$ through $v_i$ gives an induced circuit in $X$
no longer than $\gamma$. By $\kappa$-largeness of $X$ we obtain
\[
 \kappa \le |P| + 2 \le \ell < k_0 \le \kappa,
\]
a contradiction. This proves that $L$ is globally $k_0$-large.
\end{proof}

\subsection{Distant links with compatible orientations}\label{sec:separation}

\begin{lemma}\label{lem:jsinput}
For every $d \ge 2$ and $k \ge 6$, there exists a finite orientable
$k$-large $d$-pseudomanifold $X$, gallery-connected and with exactly two
chambers incident to each panel, carrying a simplicial action of a finite
group $Q$ acting freely and transitively on the chambers, with quotient
a single $d$-simplex. Each panel is fixed
pointwise by an involution in $Q$ interchanging its two chambers.
\end{lemma}

\begin{proof}
This follows from \cite[Proposition~19.1 and Corollary~19.2]{JS}, taking
all panel groups to have order two. By \cite[Proposition~17.1(1)]{JS},
the quotient is a single $d$-simplex, the panel stabilizers are the
conjugates of the panel groups, and the chamber stabilizers are trivial.
The nonidentity element of a panel stabilizer therefore interchanges
the two incident chambers and fixes the panel pointwise.
In the inductive construction,
every face group of codimension at least two is generated by its upper
face groups. By induction, the panel groups generate the ambient group.
Parts~(6) and~(7) of \cite[Proposition~17.1]{JS} then give gallery
connectivity and two-chamber incidence along every panel. The
orientability adjustment in the proof of \cite[Corollary~19.2]{JS}
remains a finite development with the same quotient simplex.
Part~(8) of \cite[Proposition~17.1]{JS} gives a character
$\rho\colon Q\to\Z/2$ taking the value one on each panel
involution. Here a pseudomanifold is pure and gallery-connected,
with no normality assumption on the links.
\end{proof}

Order the vertices of each chamber by their images in the quotient
simplex. Fix a chamber $D$ and write $[gD]$ for $gD$ with this order.
The character $\rho$ records the orientation of the chambers.
In particular, we may take
\[
 z_X=\sum_{g\in Q}(-1)^{\rho(g)}[gD]
\]
as a fundamental cycle. Every chamber occurs once. On a panel shared
by $gD$ and $gsD$ the orders agree and the signs are opposite, since
$s$ is the corresponding panel involution of $D$. In particular
$h_\#z_X=(-1)^{\rho(h)}z_X$. In these orientations the cycle condition
equates coefficients across every panel, hence throughout by gallery
connectivity. Thus
$H_d(X;R) \cong R$ (generated by the image of $z_X$) for every
commutative unital ring~$R$.

Let $Q^+=\ker\rho$ and fix a vertex $w$ of $D$. The orbit $Q^+w$ meets every chamber $hD$. Indeed, if $\tau$ is the involution
of a panel of $D$ containing $w$, then $hw=h\tau w$ and exactly one
of $h,h\tau$ belongs to $Q^+$.

Fix $d,r\ge2$ and $k_0\ge7$. Use Lemma~\ref{lem:jsinput} with
\[
 \delta=k_0+2,\qquad k=r(\delta+2).
\]
Since $X$ is aspherical by \cite[Theorem~4.1(1)]{JS} and
$H_d(X;\Z)\cong\Z$, its fundamental group is nontrivial.
Let $\gamma$ be a shortest edge loop in $X^{(1)}$ that is not
null-homotopic in $X$. It is a simple cycle, since splitting at
a repeated vertex would give a shorter essential loop. Moreover,
the distance in $X^{(1)}$ between any two vertices on $\gamma$ is
the length of the shorter arc between them. A path shorter than
both arcs would give two shorter loops, at least one essential.
In particular $\gamma$ is induced. It cannot be a triangle by
flagness, so $|\gamma|\ge k$.

\begin{figure}[htbp]
\centering
\begin{tikzpicture}[diagram]
 \begin{scope}[xshift=-3.5cm]
   \fill[figblue!9] (0,1.12) -- (-2.12,0) -- (0,-1.12) -- cycle;
   \fill[figink!4] (0,1.12) -- (2.12,0) -- (0,-1.12) -- cycle;
   \draw (0,1.12) -- (-2.12,0) -- (0,-1.12) -- (2.12,0) -- cycle
         (0,1.12) -- (0,-1.12);
   \foreach \p in {(0,1.12),(-2.12,0),(2.12,0),(0,-1.12)}
     \fill \p circle (1.7pt);
   \draw[->,figblue,thick] (-.15,-.42) -- (-.15,.42);
   \draw[->,figblue,thick] (.15,.42) -- (.15,-.42);
   \node at (-.96,0) {$D$};
   \node at (.96,0) {$\tau D$};
   \node[below] at (0,-1.12) {$w$};
   \draw[->] (-1.66,.62) to[out=47,in=133] node[above] {$\tau$} (1.66,.62);
 \end{scope}
 \begin{scope}[xshift=3.15cm]
   \draw (0,0) ellipse (2.05 and 1.15);
   \node at (0,0) {$\gamma$};
   \foreach \i/\xx/\yy/\dx/\dy/\pos in {1/0/1.15/0/1.84/left,2/1.775/-.575/2.44/-1.02/above right,3/-1.775/-.575/-2.44/-1.02/above left} {
     \draw[dashed] (\xx,\yy) -- (\dx,\dy);
     \fill (\xx,\yy) circle (1.65pt);
     \draw[figblue,fill=white,line width=.85pt] (\dx,\dy) circle (2.25pt) node[\pos] {$v_{\i}$};
   }
   \node at (0,.78) {$u_1$};
   \node at (1.30,-.36) {$u_2$};
   \node at (-1.30,-.36) {$u_3$};
   \node at (1.93,.88) {$11$};
   \node at (-1.93,.88) {$\ge 11$};
   \node at (0,-1.47) {$11$};
 \end{scope}
\end{tikzpicture}
\caption{Choosing the centers. Left, the panel involution fixes
$w$ and the two chambers induce opposite orientations on the
panel. Right, for $r=3$ and $\delta=9$, the three arcs of
$\gamma$ have lengths $11$, $11$, and at least $11$. Each dashed
segment represents a move of at most one edge to $v_i\in Q^+w$.
The centers are therefore at least nine edges apart.}
\label{fig:orbit}
\end{figure}
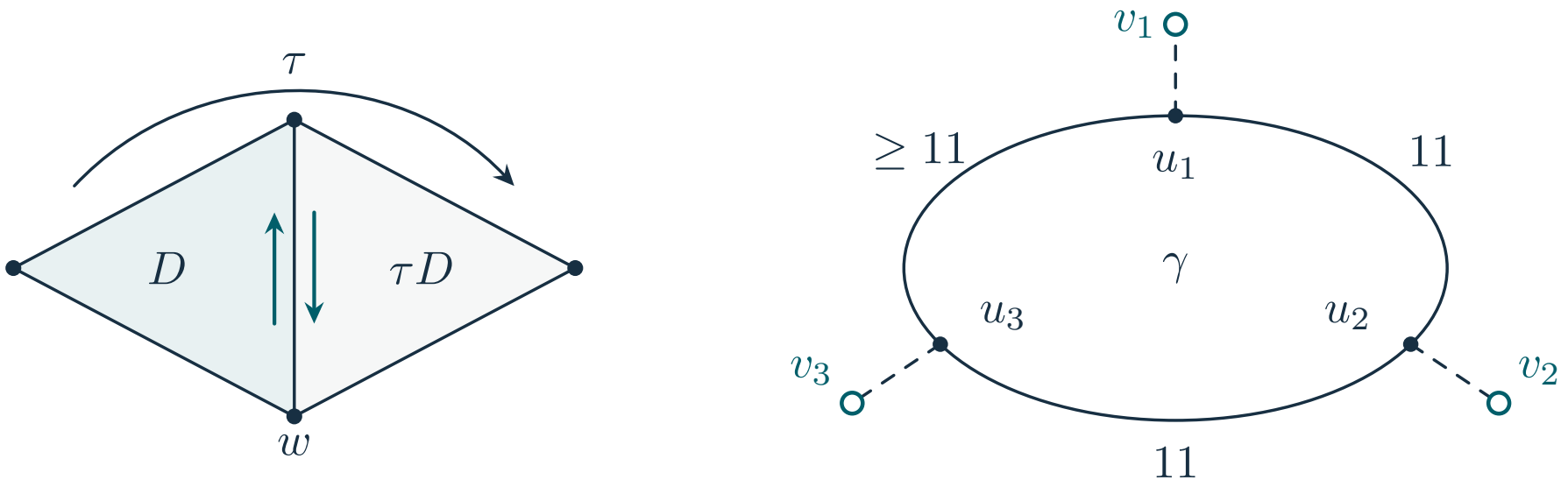

Mark the vertices $u_i$ at positions $(i-1)(\delta+2)$ along
$\gamma$ for $1\le i\le r$. Even the last gap, from $u_r$ back to
$u_1$, has length at least $\delta+2$. In any chamber containing
$u_i$ choose $v_i=h_iw$ with $h_i\in Q^+$ as above
(Figure~\ref{fig:orbit}). Then
\[
 d_{X^{(1)}}(v_i,v_j)\ge d_{X^{(1)}}(u_i,u_j)-2\ge\delta
 \qquad(i\ne j).
\]
Set $g_i=h_1h_i^{-1}$ and $\phi_i=g_i|_{B_i}$, where
$B_i=\lk_X(v_i)$. Then $g_i(v_i)=v_1$, $g_1=1$, and each $g_i$
preserves $z_X$.

Write $D=[w_0,\ldots,w_d]$ with $w_0=w$, and set $H_j=\operatorname{Stab}_Q(w_j)$.
The $w_j$ represent distinct orbits. Label each vertex $gw_j$ by
$(j,gH_j)$ and call $j$ its type. Every chamber has one vertex of
each type. The map $g_i$ acts by left multiplication on the cosets
and preserves the types.

This description also gives a finite search for the input data.
Enumerate finite groups $Q$ by order, and for each one enumerate
tuples $(H_0,\ldots,H_d,\rho)$ of subgroups and a character to $\Z/2$.
For each $g\in Q$ form the chamber
\[
                 [(0,gH_0),\ldots,(d,gH_d)]
\]
and include its faces. Check distinctness of chambers, gallery
connectivity, $k$-largeness, two occurrences of each panel with
opposite induced signs in $z_X$, and the separation of $r$ vertices
in $(\ker\rho)w_0$. All tests are finite. Existence of the data
proved above guarantees termination.

\subsection{The common link and the top boundary map}\label{sec:homology}

Let $S_i = \st_X(v_i) = v_i * B_i$ denote the closed star of $v_i$ in $X$,
and set $S = \coprod_{i=1}^r S_i$. Form $A$ by keeping precisely those
simplices of $X$ that contain none of the vertices $v_1,\ldots,v_r$.
Thus the base $B_i$ of each cone survives in $A$, and
$C = A \cap S = \coprod_{i=1}^r B_i$.
Because $d_{X^{(1)}}(v_i,v_j) \ge \delta \ge 9$, the closed stars $S_i$
are pairwise disjoint contractible cones with $X = A \cup S$. For every
commutative unital ring $R$ and $d \ge 2$, the long exact sequence of
$(X,S)$ together with simplicial chain excision gives
\[
 H_d(A,C;R) \cong H_d(X,S;R) \cong H_d(X;R) \cong R.
\]

Decompose the fundamental $d$-cycle as
\[
 z_X = a + \sum_{i=1}^r s_i,
\]
where $a$ is supported on $A$ and each $s_i$ is supported on $S_i$. Then
$\partial z_X = 0$ yields
\[
 \partial a = \beta_1 + \cdots + \beta_r, \qquad \beta_i \coloneqq -\partial s_i,
\]
where each $\beta_i$ is a $(d-1)$-cycle supported on~$B_i$. Every
$(d-1)$-simplex $\sigma$ of $B_i$ is a panel of $X$ incident to exactly
two chambers, namely the cone $v_i * \sigma \subset S_i$ and a second chamber,
which lies in $A$. Indeed, if the second chamber contained $v_j$ for
$j\ne i$, any vertex of $\sigma$ would give a path of length two from
$v_i$ to $v_j$, contradicting the separation of the centers.
Consequently, $\beta_i$ has coefficient $\pm 1$ on every
$(d-1)$-simplex of~$B_i$.

To form $q\colon A\to L_{d,r}$, replace each vertex $b\in B_i$ by
$\phi_i(b)=g_i(b)\in B=B_1$ and fix exterior vertices. Keep the
resulting vertex sets of simplices, discarding duplicates. Thus
$f_j(L_{d,r})=f_j(X)-r f_{j-1}(B)-(r-1)f_j(B)$ for $0\le j\le d$,
where $f_j$ counts $j$-simplices and $f_{-1}(B)=1$. We lose first
the simplices containing a center, then the extra copies of $B$.

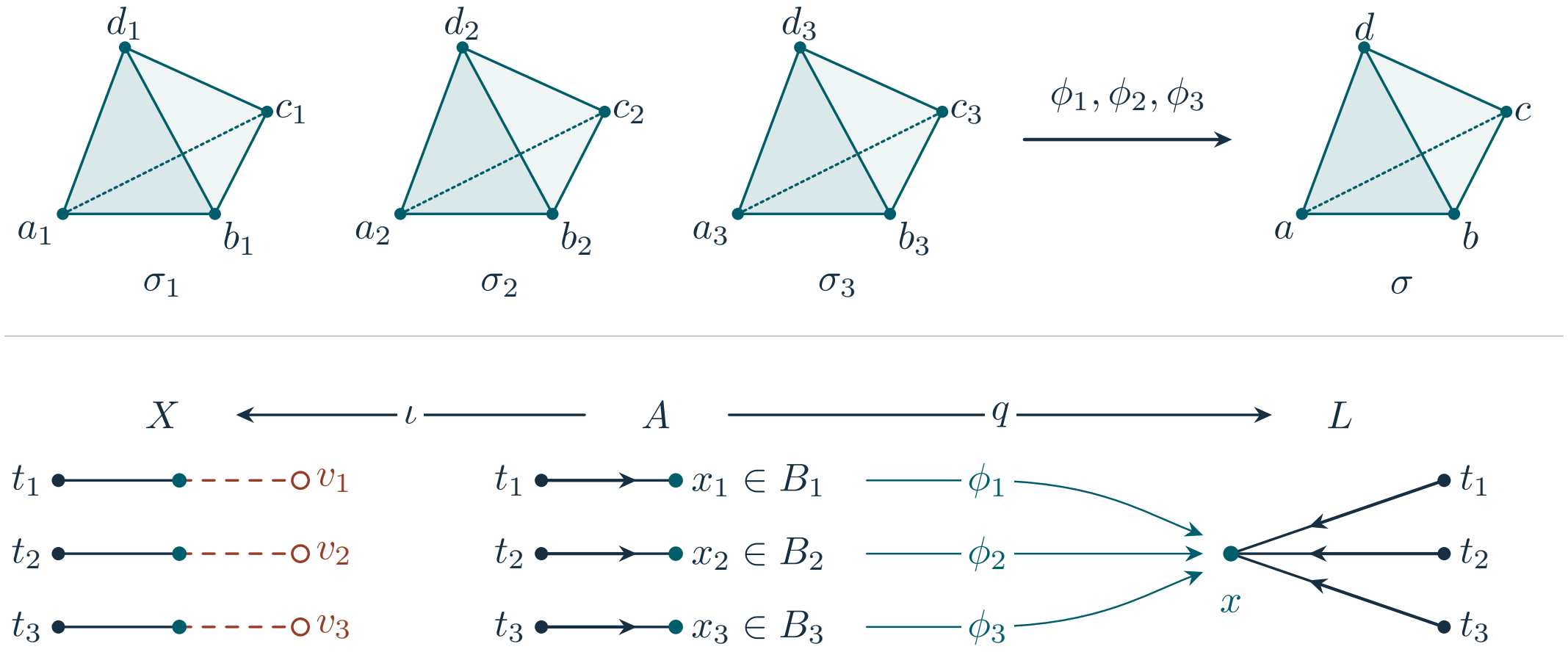
\begin{figure}[htbp]
\centering
\begin{tikzpicture}[diagram]
  \foreach \i/\dx in {1/0,2/3.04,3/6.08,4/11.16} {
    \begin{scope}[xshift=\dx cm]
      \ifnum\i=4 \def\subi{}\else\def\subi{_{\i}}\fi
      \coordinate (a) at (-.9,-.52);
      \coordinate (b) at (.47,-.52);
      \coordinate (c) at (.94,.4);
      \coordinate (d) at (-.34,.98);
      \fill[figblue!6] (a)--(b)--(c)--(d)--cycle;
      \fill[figblue!14] (a)--(b)--(d)--cycle;
      \draw[figblue] (a)--(b)--(c)--(d)--cycle (b)--(d);
      \draw[figblue,densely dotted] (a)--(c);
      \foreach \v/\pos in {a/below left,b/below right,c/right,d/above}
         \fill[figblue] (\v) circle (1.55pt)
                  node[\pos,inner sep=1.65pt,text=figink] {$\v\subi$};
      \ifnum\i=4
        \node at (0,-1.16) {$\sigma$};
      \else
        \node at (0,-1.16) {$\sigma_{\i}$};
      \fi
    \end{scope}
  }
  \draw[->,line width=.85pt] (7.76,.15)--(9.63,.15)
     node[midway,above=3pt] {$\phi_1,\phi_2,\phi_3$};
  \draw[figink!30,line width=.36pt] (-1.42,-1.62)--(12.61,-1.62);
  \begin{scope}[yshift=-3.58cm]
    \node at (0,1.25) {$X$};
    \node at (4.44,1.25) {$A$};
    \node at (10.6,1.25) {$L$};
    \draw[<-] (.66,1.25) -- node[fill=white,inner sep=1.6pt] {$\iota$} (3.8,1.25);
    \draw[->] (5.1,1.25) -- node[fill=white,inner sep=1.6pt] {$q$} (9.99,1.25);
    \coordinate (x) at (9.62,0);
    \foreach \i/\h in {1/.66,2/0,3/-.66} {
      \draw (-.94,\h) -- (.15,\h);
      \fill (-.94,\h) circle (1.7pt) node[left] {$t_{\i}$};
      \draw[figred, dashed] (.15,\h) -- (1.24,\h);
      \draw[figred,fill=white] (1.24,\h) circle (2.1pt) node[right] {$v_{\i}$};
      \fill[figblue] (.15,\h) circle (1.85pt);
      \draw (3.41,\h) -- (4.62,\h);
      \fill (3.41,\h) circle (1.7pt) node[left] {$t_{\i}$};
      \draw[->,line width=.8pt] (3.41,\h) -- (4.27,\h);
      \fill[figblue] (4.62,\h) circle (1.85pt);
      \node[right] at (4.62,\h) {$x_{\i}\in B_{\i}$};
      \draw[->,figblue,line width=.47pt] (6.34,\h)--(7.35,\h)
          .. controls (8.4,\h) and (8.82,{.57*\h}) .. (9.37,{.25*\h});
      \node[fill=white,inner sep=1.55pt,text=figblue] at (7.43,\h) {$\phi_{\i}$};
      \draw (x) -- (11.54,\h);
      \fill (11.54,\h) circle (1.7pt) node[right] {$t_{\i}$};
      \draw[->,line width=.8pt] (11.54,\h) -- (10.32,{.365*\h});
    }
    \fill[figblue] (x) circle (2pt) node[below=3pt] at (9.62,-.13) {$x$};
  \end{scope}
\end{tikzpicture}
\caption{Identifying three links. Above, for $d=4$, vertices
with the same letter are identified to give a single tetrahedron
$\sigma$. Below, the transverse segments pass through the facet
barycenters $x_i$ in the geometric realization. Removing the open
stars deletes the dashed portions and retains the $x_i$. The map
$q$ identifies the $x_i$ at $x$ and keeps the $t_i$ distinct.
The short arrows point out of the surviving chambers across the
common facet. All three boundary contributions have the same sign.}
\label{fig:three-links}
\end{figure}

Each $g_i\in Q^+$ preserves $z_X$ and sends $S_i$ to $S_1$, so
$(g_i)_\#s_i=s_1$ and $(\phi_i)_\#\beta_i=\beta_1\eqqcolon\beta$. Hence
\begin{equation}\label{eq:common-boundary}
                 \partial q_\#a=\sum_i(\phi_i)_\#\beta_i=r\beta.
\end{equation}
Fix a facet $\sigma$ of $B$ with barycenter $x$ and let
$\sigma_i=\phi_i^{-1}(\sigma)$ with barycenter $x_i$.
Write $T_i=t_i*\sigma_i$ for the chamber that survives at
$\sigma_i$. The facet $\sigma_i$ has types $1,\ldots,d$, so
$t_i$ has type zero. No $B_j$ contains a vertex of type zero.
Consequently $q$ fixes every $t_i$. These vertices are distinct,
since $t_i=t_j$ for $i\ne j$ would give a path of length four
between the centers, through vertices of $\sigma_i$ and $\sigma_j$.
Thus the chambers $q(T_i)=t_i*\sigma$ have precisely the common
facet $\sigma$. Figure~\ref{fig:three-links} shows the inclusion
$\iota\colon A\hookrightarrow X$ and the quotient at this facet.

Since $\dim B = d-1$, the complex $B$ has no $d$-chains and hence no
$(d-1)$-boundaries. Because
$\beta$ has coefficients $\pm1$ on the facets of~$B$, the
homomorphism
\[
 R \longrightarrow H_{d-1}(B;R), \qquad c \longmapsto c[\beta],
\]
is split injective. A left inverse takes the coefficient of one
fixed facet oriented to have coefficient $1$ in $\beta$.

\smallskip
\noindent\emph{A four-dimensional example.}
For $d=4$, $r=3$, $k_0=7$ we have $\delta=9$, $k=33$.
Mark positions $0,11,22$ on a shortest essential edge loop as in
Figure~\ref{fig:orbit}. Moving each mark at most one step to $Q^+w$
leaves the centers at least nine edges apart. Now $\sigma_i$ is
a tetrahedron. At the common tetrahedron $\sigma$ the three
surviving $4$-simplices meet as in Figure~\ref{fig:three-links}.
Orient the surviving chambers by $q_\#a$ and $\sigma$ by $\beta$.
The row of the top boundary matrix indexed by $\sigma$ then has
three nonzero entries, all $+1$. Equation~\eqref{eq:common-boundary}
gives $\partial q_\#a=3\beta$. The calculation below yields
$H_4(L_{4,3};\F_2)=0$ and $H_4(L_{4,3};\F_3)\cong\F_3$.
The prime restriction in Theorem~\ref{manifold} enters at the
subsequent manifold construction.

\begin{proof}[Proof of Theorem~\ref{mainseed}]
Let $L = L_{d,r}$ be constructed as above from the parameters $d \ge 2$,
$r \ge 2$, and $k_0 \ge 7$. By Proposition~\ref{globalglue}, $L$ is a
finite globally $k_0$-large simplicial complex of the same dimension
as~$A$. Because the exterior chamber incident to any $(d-1)$-simplex of
$B_1$ survives in $A$, we have $\dim L = \dim A = d$. To see that $A$
(and hence $L$) is connected, note that since the vertices
$v_1,\ldots,v_r$ are pairwise nonadjacent, every chamber and every panel
of $X$ contains at most one of them. Deleting $\{v_1,\ldots,v_r\}$ from a
gallery in $X$ leaves each residual chamber connected (as $d \ge 2$) and
each residual common panel nonempty. Thus $A$ is connected.

Every simplex outside $B$ lifts uniquely to a simplex of $A$ outside $C$
by Lemma~\ref{glue}. Hence $q$ induces an isomorphism of relative
simplicial chain complexes $C_*(A,C;R)\to C_*(L,B;R)$.
The class $[a]$ corresponds to $[z_X]$ in $H_d(X,S;R)$ since
$z_X-a$ is supported on $S$. Thus $q_*[a]$ generates $H_d(L,B;R)$.
Since $H_d(B;R) = 0$, the long exact sequence
of the pair $(L,B)$ gives an exact sequence
\[
 0 \longrightarrow H_d(L;R) \longrightarrow H_d(L,B;R) \cong R
   \xrightarrow{\ \partial_*\ } H_{d-1}(B;R),
\]
where $\partial_*(1)=r[\beta]$ by \eqref{eq:common-boundary}. By
injectivity of $c \mapsto c[\beta]$, we obtain
\[
 H_d(L;R) \cong \ker\partial_* = \ann_R(r)
\]
for every commutative unital ring~$R$.

Over $\Z$ this gives $H_d(L;\Z)=0$. We can also read the torsion
directly from the boundary matrix. Orient the chambers by $\bar a=q_\#a$.
Each panel outside $B$ gives a difference of chamber coefficients,
since both chambers at its unique lift survive. A panel in $B$,
oriented by $\beta$, gives a sum of $r$ coefficients, all with sign
$+1$. Join chambers across panels outside $B$. Relative top cycles
are exactly the chains with constant coefficients on each component
of this graph. Since there are no $(d+1)$-chains, $H_d(L,B;\Z)\cong\Z$
implies that the graph is connected. Use the coefficient at a root and the differences
along a spanning tree as unimodular coordinates. Eliminating the tree
rows leaves zeros outside $B$ and $r$ times the root coefficient on
each panel in $B$. Thus the nonzero Smith entries of $\partial_d$
are $1,\ldots,1,r$. Since $\operatorname{im}\partial_{d-1}$ is free,
$\Tor H_{d-1}(L;\Z)\cong\Z/r$, generated by $[\beta]$.
Indeed $\partial\bar a=r\beta$, and any chain bounding $k\beta$
is constant on the graph, so $r$ divides $k$.
The universal coefficient theorem for
integral cohomology then gives $H^d(L;\Z) \cong \Z/r$.

Finally, since $L$ is globally (and hence locally) $k_0$-large with
$k_0 \ge 7$, \cite[Theorem~4.1(1) and Corollary~2.2]{JS} imply that the
universal cover of $L$ is contractible and that $\Pi \coloneqq \pi_1 L$ is
word-hyperbolic (acting freely and cocompactly on a $7$-systolic
complex). Because $L$ is a finite $d$-dimensional classifying space
$K(\Pi,1)$, the group $\Pi$ is torsion-free and satisfies
$\cdim_{\Z}\Pi \le d$. Choosing any prime $p \mid r$, the nonvanishing of
$H_d(\Pi;\F_p) = H_d(L;\F_p) \cong \F_p$ gives
$d \le \cdim_{\F_p}\Pi \le \cdim_{\Z}\Pi \le d$, so $\cdim_{\Z}\Pi = d$.
\end{proof}

\begin{proof}[Proof of Corollary~\ref{prescribe}]
If $T = 0$, a single $d$-simplex satisfies all assertions. Otherwise,
decompose $T \cong \bigoplus_j \Z/r_j$ with integers $r_j \ge 2$, and let
$L$ be the one-point union of the complexes $L_{d,r_j}$ supplied by
Theorem~\ref{mainseed}. Every clique on at least two vertices and every
simple cycle in $L$ is contained in a single wedge summand, so $L$ is
globally (hence locally) $k_0$-large of dimension~$d$. By
\cite[Theorem~4.1(1) and Corollary~2.2]{JS}, $L$ is aspherical with
torsion-free word-hyperbolic fundamental group $\Pi = \pi_1 L$. Positive-degree
homology and cohomology split as direct sums over the summands, giving
$H_d(L;\Z) = 0$ and $\Tor H_{d-1}(L;\Z) \cong H^d(L;\Z) \cong T$.
Choosing a prime $p$ dividing $|T|$ gives $H_d(L;\F_p) \ne 0$, whence
$\cdim_{\Z}\Pi = d$ as above.
\end{proof}

\section{Smooth thickenings}\label{sec:thickening}

For a flag complex $L$ with vertex set $V$, the graph product
$G_L$ of groups $G_v$ is their free product with the added relations
$[G_v,G_w]=1$ for every edge $vw$. Taking all $G_v=\Z/2$ gives
the right-angled Coxeter group $W_L$. We use the cubical Davis
chamber $K_L$, the union in $[0,1]^V$ of the coordinate cubes
indexed by simplices of $L$, with mirrors $t_v=1$. Their union
is denoted by $\partial K_L$. The basic construction $U(G_L,K_L)$
glues copies of $K_L$ indexed by $G_L$, identifying $(g,t)$ with
$(g',t)$ when $g^{-1}g'$ belongs to the subgroup generated by the
$G_v$ for which $t_v=1$~\cite[\S5.1]{AOS}.

\begin{theorem}\label{sc:thm:thick}
Let $d \ge 3$, set $n = 2d+1$, and let $L$ be a finite $d$-dimensional
flag complex with $H_d(L;\F_2) = 0$. Let $G_L$ be a graph product of
nontrivial finite groups over $L^{(1)}$. Then there exist a torsion-free
finite-index subgroup $\Gamma \le G_L$ and a compact smooth aspherical
$n$-manifold $N_s$ with connected boundary such that
\[
 \pi_1 N_s \cong \Gamma, \qquad
 \pi_1(\partial N_s) \xrightarrow{\;\cong\;} \pi_1 N_s, \qquad
 N_s \simeq Z,
\]
where $Z$ is a finite $K(\Gamma,1)$ of dimension at most $d+1$.
\end{theorem}

\begin{lemma}\label{sc:lem:chamber}
Let $S$ be a finite flag PL triangulation of $S^{n-1}$, let $W_S$ be its
right-angled Coxeter group, and let $K_S$ be the standard Davis chamber.
Then there exist a smooth manifold with corners $C$ carrying the same
labeled mirror structure as $K_S$ and a mirror-preserving homeomorphism
$f \colon C \to K_S$. Moreover, the basic construction $U(W_S,C)$ admits
a proper smooth reflection action of $W_S$ and a $W_S$-equivariant
homeomorphism
\[
 F \colon U(W_S,C) \longrightarrow U(W_S,K_S) = \Sigma_S.
\]
\end{lemma}

\begin{proof}
Every simplex link in the PL sphere $S$ is a PL sphere. In particular,
every $3$-dimensional link bounds a smooth $4$-ball. By
\cite[Theorem~2.2(3)]{Davis14} (compare \cite[Theorem~10.8.5]{DavisBook}),
there exists a smooth contractible-faced resolution $C$ of the cone
on~$S$, while $K_S$ with its dual faces is a topological
contractible-faced resolution of the same cone~\cite[Example~2.1]{Davis14}.
By topological uniqueness of contractible-faced resolutions
(\cite[Lemma~2.5]{Davis14} and the paragraph following it), we construct
$f \colon C \to K_S$ inductively over the poset of faces, starting with
$0$-dimensional faces and following the given nerve identification. At
each step, the previously defined maps assemble into a homeomorphism
between the boundaries of two compact contractible faces, which extends
across the face by \cite[Lemma~2.5]{Davis14}. Including the top-dimensional
face yields a homeomorphism $f \colon C \to K_S$ preserving each labeled
mirror.

Write $V = S^{(0)}$ and $V(c) = \{v \in V : c \in C_v\}$. In the basic
construction, $(w,c)$ and $(w',c)$ are identified if and only if
$w^{-1}w' \in W_{V(c)}$. Since $f$ preserves mirrors, $V(c) = V(f(c))$,
so the map $F([w,c]) = [w,f(c)]$ is well defined, continuous, and
$W_S$-equivariant, with continuous inverse $[w,x] \mapsto [w,f^{-1}(x)]$.

Finally, the mirror structure is $W_S$-finite. Every nonempty mirror
intersection corresponds to a simplex of $S$, whose special subgroup is a
finite elementary abelian $2$-group. By
\cite[Proposition~10.1.10 and Remark~10.1.11]{DavisBook}, $U(W_S,C)$
admits a smooth manifold structure with a proper smooth reflection action
of~$W_S$.
\end{proof}

\begin{lemma}\label{sc:lem:ends}
Let $U$ be a connected, one-ended smooth open $n$-manifold ($n \ge 7$) of
finite homotopy type. Suppose that the end fundamental group
$\pi_1(\epsilon)$ is stable and that the canonical homomorphism
$j \colon \pi_1(\epsilon) \to \pi_1 U$ is an isomorphism. Then $U$ is
diffeomorphic to the interior of a compact smooth $n$-manifold $N_s$ with
connected boundary, and the boundary inclusion induces an isomorphism
$\pi_1(\partial N_s) \xrightarrow{\cong} \pi_1 N_s$.
\end{lemma}

\begin{proof}
This is the smooth counterpart of \cite[proof of Theorem~6.6]{AOS},
deduced directly from Siebenmann's smooth end theorems~\cite{Sie}.
Because $U$ has finite homotopy type, $\pi_1 U$---and hence
$\pi_1(\epsilon)$---is finitely presented. By \cite[Theorem~3.10]{Sie}, $U$
admits arbitrarily small smooth $1$-neighborhoods $V$ of the end with
connected boundary $\partial V$ and compact complement
$A = U \setminus \Int V$, such that the inclusions induce isomorphisms
\[
 \pi_1(\partial V) \cong \pi_1 V \cong \pi_1(\epsilon) \cong \pi_1 U.
\]
The compact manifold $A$ is connected. Its connected boundary
$\partial A = \partial V$ lies in a single component, and any other
component of $A$ would be closed and open in $U$, contradicting the
connectedness of~$U$. By van Kampen's theorem, $\pi_1 A \to \pi_1 U$ is
an isomorphism.

Choosing compatible smooth triangulations of $A$ and $V$ along
$\partial V$ presents $U = A \cup_{\partial V} V$ as a CW triad. Since
$U$ and $\partial V$ are finitely dominated and the inclusion-induced maps
$\pi_1 A \to \pi_1 U$ and $\pi_1 V \to \pi_1 U$ are isomorphisms
(hence admit left inverses), \cite[Complement~6.6(b)]{Sie}
implies that $V$ is finitely dominated. Thus the end of $U$ is tame.
Because the compact manifolds $A$ and $\partial V$ have finite homotopy
type, the sum theorem \cite[Theorem~6.5]{Sie} gives
\[
 0 = \sigma(U) = i_* \sigma(V) \quad \text{in } \widetilde{K}_0(\Z[\pi_1 U]),
\]
where $i \colon V \hookrightarrow U$ is the inclusion. Since $\pi_1 V \to \pi_1 U$
is an isomorphism, $i_*$ is an isomorphism and hence
$\sigma(V)=0$. The closed neighborhood $V$ has compact frontier and
one end since $U$ differs from it by a relatively compact set.
Let $r$ be the inverse of $\pi_1(\epsilon)\to\pi_1 V$. By
\cite[Proposition~6.11]{Sie}, the smooth end obstruction is
$\sigma(\epsilon)=r_*\sigma(V)=0$. Since $n \ge 7 > 6$,
\cite[Theorems~5.7 and~5.8]{Sie} show that $U$ is diffeomorphic to the
interior of a compact smooth manifold $N_s$ with connected boundary. A
smooth collar of $\partial N_s$ computes the stable end fundamental group
and its map into $\pi_1 U$, proving that
$\pi_1(\partial N_s) \to \pi_1 N_s$ is an isomorphism.
\end{proof}

\begin{remark}\label{sc:rem:endobs}
Lemma~\ref{sc:lem:ends} computes the end obstruction directly for the
smooth structure on~$U$, without invoking category independence of end
obstructions or vanishing of $\widetilde{K}_0(\Z\Gamma)$.
\end{remark}

\begin{proof}[Proof of Theorem~\ref{sc:thm:thick}]
Apply \cite[Theorem~6.1]{AOS} with its dimension parameter set to $d+1$.
The octahedralization $OL$ replaces each vertex by a pair of
points and each simplex by the join of its vertex pairs. By
\cite[Corollary~6.4 and Theorem~6.5]{AOS}, there exist a torsion-free
finite-index subgroup $\Gamma \le G_L$ embedded in the right-angled
Coxeter group $W_{OL}$, and a full embedding of $OL$ into a flag
triangulated $2d$-sphere~$S$.

We explain why $S$ can be chosen to be a PL sphere with the
given triangulation of $OL$ intact. The embedding in
\cite[Theorem~5.1]{ADOS} is PL. Apply the argument of
\cite[proof of Proposition~2.2]{ADOS} in the ambient dimension
$2d>d+2$. In this codimension Akin's local unknottedness criterion
and the triangulation extension result in \cite[Theorem~2.1]{ADOS}
extend the triangulation of $OL$ to a PL triangulation of
$S^{2d}$. The relative subdivision of \cite[Lemma~1.2]{ADOS}
preserves the PL structure, makes $S$ flag, and makes $OL$ full.

For clarity we describe the open thickening in the proof of
\cite[Theorem~6.1]{AOS}. Take a locally finite PL triangulation
of $\Sigma_S/\Gamma$ in which $Y=\Sigma_{OL}/\Gamma$ is a full
subcomplex, subdividing if necessary. For a full subcomplex $F$
let $t_F$ be the sum of the barycentric coordinates at its vertices.
Put $N'=\{t_Y>0\}$. Normalizing the coordinates on $Y$ to have
sum one and setting all others to zero gives a retraction onto
$Y$. Straight segments in each simplex give a deformation retraction.

Exhaust $Y$ by increasing finite full subcomplexes $C_i$,
$i\ge1$. The compact sets $A_i=\{t_{C_i}\ge 2^{-i}\}$ exhaust
$N'$ by their interiors, and $A_i\subset\Int A_{i+1}$. On
$N'\setminus C_i$ decrease $t=t_{C_i}<1$ linearly to
$\min(t,2^{-i-1})$, rescaling the two groups of coordinates
proportionally and fixing $t=0$. The support stays unchanged.
This retracts $N'\setminus C_i$ and $N'\setminus A_i$ onto
the same subspace. As $\dim C_i\le d+1$, the codimension is at
least three. PL general position for paths and disks shows that
$N'\setminus C_i$ is connected and its inclusion induces an
isomorphism on fundamental groups. The same holds for
$N'\setminus A_i$. With base points along a common ray these
isomorphisms commute with inclusions. Thus $N'$ has one end
and its stable end fundamental group maps isomorphically to
$\pi_1N'\cong\Gamma$.

Although $Y$ itself need not be a finite complex, $N'$ is
homotopy equivalent to the finite classifying space
\[
 Z = U(G_L,K_L)/\Gamma
\]
of dimension at most $d+1$ from \cite[Section~5.1]{AOS}.

By Lemma~\ref{sc:lem:chamber}, the proper smooth reflection action of
$W_S$ on $U(W_S,C)$ has finite point stabilizers. Since $\Gamma$ is
torsion-free, it acts freely and properly on $U(W_S,C)$, so the quotient
\[
 A_s = U(W_S,C)/\Gamma
\]
is a smooth $n$-manifold, and the $W_S$-equivariant homeomorphism $F$
descends to a homeomorphism $\bar{F} \colon A_s \to \Sigma_S/\Gamma$. Set
$U = \bar{F}^{-1}(N')$. Then $U$ is an open smooth submanifold of $A_s$
homeomorphic to $N'$, so $U$ is connected, one-ended, homotopy
equivalent to the finite complex~$Z$, and has stable end fundamental
group mapping isomorphically onto $\pi_1 U \cong \Gamma$. Applying
Lemma~\ref{sc:lem:ends} to $U$ yields a compact smooth $n$-manifold $N_s$
with connected boundary and $\pi_1(\partial N_s) \xrightarrow{\cong} \pi_1 N_s$.
Since $\Int N_s \simeq N_s$, we have $N_s \simeq Z$, and in particular
$N_s$ is aspherical.
\end{proof}

\begin{remark}\label{sc:rem:marking}
Theorem~\ref{sc:thm:thick} produces a smooth representative of the
required homotopy type without passing to a further finite-index
subgroup beyond that of \cite[Theorem~6.1]{AOS}. We use $\bar{F}$
to transport the topological exhaustion and the end invariants.
No prescribed smoothing of the boundary or of a marked PL
neighborhood is needed.
\end{remark}

\begin{remark}[Five-dimensional $\pi$--$\pi$ thickening obstruction]\label{sc:rem:dim5}
For any odd prime $p$, Theorem~\ref{mainseed} with $d=2$ and $r=p$
gives $H_2(L;\F_2)=0$ and $H_2(L;\F_p)\ne0$. In dimension two
the first vanishing alone does not imply that $OL$ embeds PL
in $S^4$. Avramidi and Nguy\~{\^e}n-Phan~\cite[Proposition~10]{AP}
give a counterexample using a sufficiently fine flag triangulation
of the Moore space $S^1\cup_3D^2$ (see also \cite[Theorem~III.7]{AOS}).
This example does not decide embeddability for $OL_{2,p}$.
There is a further restriction on the thickening itself.

Indeed, let $N$ be a compact connected orientable aspherical $5$-manifold
with nonempty connected boundary $B = \partial N$ such that the inclusion
$i \colon B \hookrightarrow N$ induces an isomorphism
$i_* \colon \pi_1 B \xrightarrow{\cong} \pi_1 N$. Since $\pi_2 N = 0$ and
$i_*$ is an isomorphism, the homotopy long exact sequence of $(N,B)$ gives
$\pi_1(N,B) = \pi_2(N,B) = 0$. By the relative Hurewicz theorem,
$H_1(N,B;\Z) = H_2(N,B;\Z) = 0$, and hence $H_2(N,B;R) = 0$ for every
commutative ring~$R$ by the universal coefficient theorem.
Poincar\'e--Lefschetz duality then yields
$H^3(N;\F) \cong H_2(N,B;\F) = 0$, and therefore $H_3(N;\F) = 0$, for
every field~$\F$ (whence also $H_3(N;\Z) = 0$ since $H_3(N;\Z)$ is
finitely generated). Moreover, for any connected finite cover $N' \to N$,
surjectivity of $i_*$ implies that $\partial N'$ is connected and that
$\pi_1(\partial N') \to \pi_1 N'$ remains an isomorphism. Hence
$H_3(N';\F) = 0$ for every such $N'$, so
$\underline{\beta}_3(N;\F) = 0$. Thus a five-dimensional seed satisfying
these hypotheses supplies only a zero lower bound for degree-three
growth in the closed manifold via \cite[Theorem~E]{AOS}.
\end{remark}

\section{Smooth realization of the hyperbolic closure}\label{sec:closure}

We realize the resolved chambers and their reflections together as
a regular level. The main point is that the coordinates used to fold
a chamber only need to be independent along the open faces on which
they are positive. This leaves room to make them smooth across the
other faces.

Let $N_s$ be a compact connected smooth $n$-manifold with nonempty
connected boundary $B$. We have in mind the manifold of
Theorem~\ref{sc:thm:thick}, with $n=2d+1\ge7$. Let $T$ be a finite
smooth triangulation of $B$, let $D=bT$, and write $V=D^{(0)}$ and
$E=\{\pm1\}^V$. A \emph{marking} is a homeomorphism
$j\colon |D|\to B$. Denote by $M_0(j)$ the AOS closure $hP_D^{N_s}$
in which each truncating link is attached to a copy of $N_s$ by $j$.
Fix the Charney--Davis piece $X=\mathrm{CD}_n$ of
\cite[Theorem~E]{AOS} throughout.

Write $J\colon |D|_{\mathrm{aff}}\to B$ for the original triangulation
after subdivision. As usual, the map on each closed simplex extends
smoothly to a neighborhood in its affine span with injective
differential on that simplex. Write $\nu\colon |D|_{\mathrm{aff}}\to|D|$
for radial normalization to the spherical model below. We use
$j=J\nu^{-1}$, so $j\nu$ is exactly the given subdivision.

\begin{proposition}\label{smoothclosure}
For this marking $j$, the space $M_0(j)$ is $E$-equivariantly
homeomorphic to a closed connected smooth $n$-manifold $M_s$ with
smooth reflection action. In the given coordinates on every copy
of $N_s$, the comparison is the identity, and these copies are smooth
codimension-zero submanifolds with boundary.

If $N_s$ is aspherical and $\pi_1 B\to\pi_1 N_s$ is an isomorphism,
then $M_s\simeq M_0(j_0)$ for any other marking $j_0$.
\end{proposition}

The assertion about $j$ requires no hypothesis on fundamental
groups. It makes no assertion about smoothing a prescribed PL
structure on the closure.

\subsection{The chamber and its angular coordinates}
Color a vertex $v$ of $D$ by $c(v)=1+\dim\sigma$, where $\sigma$ is
the simplex of $T$ with barycenter $v$. Each maximal simplex of $D$
has all $n$ colors. The Davis chamber and its folding map are
\[
 K_D=\{t\in[0,1]^V:\supp t\in D\},\qquad
 t\longmapsto \left(\sum_{c(v)=i}t_v\right)_{i=1}^n .
\]
Here $\supp t=\{v:t_v\ne0\}$ and $\varnothing\in D$.
We use the chamber cubulation $P_D=U(E,K_D)$, obtained by
reflecting in the mirrors $t_v=1$~\cite[\S5.1 and \S7.2]{AOS}.
In coordinates $u_v=\epsilon_v(1-t_v)$ for $\epsilon\in E$,
the chamber cubes subdivide the coarse cubes along their coordinate
midplanes. We apply strict hyperbolization to these chamber cubes.
In the resolved-chamber description of \cite[\S7.3]{AOS},
\[
             M_0(j)=U(E,hK_D^{N_s}),
\]
where $hK_D^{N_s}$ is obtained by replacing a neighborhood of the
cone point of $hK_D$ by $N_s$ using $j$. Thus the vertices to be
resolved are precisely the cone vertices $t=0$, one per chamber,
with link $D$. At any other vertex $t=\mathbf 1_I$ of the chamber
subdivision of $P_D$, the link is $\lk_D(I)*(S^0)^{*|I|}$, a PL sphere. Indeed, each coordinate of
$I$ gives two opposite directions across a mirror, and the possible
additional directions are the simplices of $\lk_D(I)$.
The fold identifies each top cube with $[0,1]^n$ and agrees
across the mirrors. Under strict hyperbolization we therefore use one
copy of $X$ per top cube, identifying the corresponding faces by the
identity in $X$-coordinates
\cite[\S5.1 and \S7, Theorems~7.1--7.3]{AOS}. Indeed, in the fiber product of \cite[\S7.1, p.~337]{AOS},
projection to $X$ identifies the inverse image of each top cube
with $X$. On shared faces the identifications agree on all components.
Write $X_i^e$ for
the facet labeled by coordinate $i$ and value $e\in\{0,1\}$. The
two facets for a given $i$ are disjoint, incident facets meet
orthogonally, and $o=\bigcap_i X_i^0$ is a single vertex \cite[pp.~341--343]{CD}.

Realize $|D|$ as the nonnegative unit vectors $a\in\R^V$ supported
on simplices. Radial normalization identifies each affine simplex
smoothly and nondegenerately with its all-right spherical simplex. At a corner of $X$ each color
labels its inward normal axis. The gluing identifies the direction
simplices along their common faces by these labels, giving exactly
this spherical model at an original vertex.

\subsection{Smoothing the angular coordinates}
Let $a_v\colon B\to[0,1]$ denote the barycentric coordinates
of $J^{-1}$, extended by zero outside the closed star of $v$.
Our task is to smooth the map $\nu J^{-1}$ while keeping both
the support and full rank along each open simplex. A uniform
convolution can change the support at a face. Instead we let
the smoothing radius of each coordinate shrink with its value.

\begin{lemma}\label{cl:lem:angular}
There is a continuous family of homeomorphisms
$\Theta_s\colon B\to |D|$, $0\le s\le1$, with
$\Theta_0=\nu J^{-1}$, having the following properties:
\begin{enumerate}[label=\textup{(\arabic*)}]
\item For all $s$ and $p$ the equality
$\supp\Theta_s(p)=\supp J^{-1}(p)$ holds.
\item Every $\Theta_s$ maps each open simplex diffeomorphically
onto the corresponding spherical open simplex.
\item $\Theta_1$ is smooth as a map $B\to\R^V$. All derivatives
of each component vanish on its zero set.
\end{enumerate}
\end{lemma}

The target has its indicated embedding in Euclidean space.
No ambient inverse function theorem on the walls of this
embedding is intended.

\begin{proof}
\emph{Choice of smoothing scale.}
Choose any smooth metric on $B$. Each $a_v$ is Lipschitz.
Indeed the inverse of each incident top simplex has a smooth
extension near every point of that simplex by the inverse
function theorem. Locally, $a_v$ is a continuous selection
from a finite list of smooth functions with bounded derivative.
On a small coordinate line segment the upper right Dini derivatives
of the selection and its negative are bounded by the common
Lipschitz constant of the list. This follows by taking a subsequence
with the same branch and using continuity at the base point.
The one-dimensional mean-value inequality gives the assertion
in charts, and compactness gives a uniform bound.

Take a finite smooth atlas $\kappa_i$, a subordinate partition
of unity $\chi_i$ with supports compact in their charts, and a
nonnegative smooth mass-one kernel $\rho$ supported in the
unit ball of $\R^{n-1}$. For small $t>0$ put
\[
 u_v(p,t)=\sum_i\chi_i(p)\int
 \rho(z)\,a_v\bigl(\kappa_i^{-1}(\kappa_i(p)+tz)\bigr)\,dz .
\]
Only terms with points in the chart are needed. At $t=0$ put
$u_v(p,0)=a_v(p)$. Uniformly in $v$,
\[
 0\le u_v\le1,\quad |u_v-a_v|\le Ct,\qquad
 |D^k_{p,t}u_v|\le C_k t^{1-k}\quad(k\ge1)
\]
in a finite family of relatively compact coordinates covering
$B$. In a chart write the integral as convolution with a
rescaled kernel. Derivatives of positive order in the center
and scale have zero integral and $L^1$ norm at most $C_k t^{-k}$
at order $k$. Subtracting the value at the center gains a factor
$t$ by Lipschitz continuity. The derivatives of the partition
and changes of charts satisfy the same estimates.

For $0<\varepsilon$ sufficiently small define $q_v(p)$ as the
unique solution in $[0,1]$ of
\begin{equation}\label{implicit}
                 q_v(p)=u_v(p,\varepsilon q_v(p)).
\end{equation}
This is a uniform contraction, including at the zero endpoint.
Its fixed point is continuous, nonnegative, smooth on
$\{a_v>0\}$, and
\[
 (1-C\varepsilon)q_v\le a_v\le(1+C\varepsilon)q_v,\qquad
 Dq_v=\frac{D_p u_v(p,\varepsilon q_v)}
                   {1-\varepsilon\partial_tu_v(p,\varepsilon q_v)}
                    \quad\text{on }\{a_v>0\}.
\]
In particular these first derivatives are bounded independently
of $\varepsilon$. For fixed $\varepsilon$, repeated differentiation
of \eqref{implicit} gives $|D^k q_v|\le C_{k,\varepsilon}
q_v^{1-k}$ there. In the induction the term involving $D^k q_v$
on the right is absorbed as in the first derivative. A remaining
term with an order-$l$ derivative of $u_v$ costs a factor at most
$C q_v^{1-l}$ and the $l$ derivatives of its arguments have total
order $k$ and product bounded by $C' q_v^{l-k}$.
Consequently $e^{-1/q_v}$ extended by zero is smooth and flat
on $\{a_v=0\}$. For each fixed derivative the interior bound
is smaller than any prescribed positive power of $q_v$ near this
set, and $q_v(p)\le C' d(p,p_0)$ for every $p_0$ in the set.
Difference quotients at these points therefore inductively give
zero for every derivative.

\smallskip\noindent\emph{Control of tangential derivatives.}
For a simplex $\sigma\in D$, let $p\in J(\mathring{\sigma})$
and let $w,b$ be distinct vertices of $\sigma$. Set
\[
 Z_{wb}(p)=\left.dJ_{\sigma}\right|_{J^{-1}p}(e_w-e_b).
\]
On every closed coface of $[w,b]$ this formula defines a continuous
vector field. The intersection of any two such cofaces contains
$[w,b]$. The two maps agree there, so their differentials agree
in the direction $e_w-e_b$, including at boundary points by
continuity. Hence $Z_{wb}$ is well defined and continuous on the
whole closed union of cofaces.

\smallskip\noindent We use the following estimate.
Let $\varepsilon\to0$ and let $p$ vary in $J(\mathring{\sigma})$.
Suppose $v,w,b$ are vertices of $\sigma$, $w\ne b$, and
for a fixed $c>0$,
\[
                 \min(a_w(p),a_b(p))\ge c a_v(p).
\]
Then $Dq_v(p)Z_{wb}(p)=\delta_{vw}-\delta_{vb}+o(1)$,
uniformly under these assumptions.
\par
Indeed, the sampling points $p'$ in the convolution are at distance
$O(\varepsilon q_v(p))=O(\varepsilon a_v(p))$ from $p$.
For small $\varepsilon$ they all have $a_v,a_w,a_b>0$ by the
uniform Lipschitz bound. Almost every sample lies in an open
top simplex, since lower-dimensional faces have measure zero.
At such points
\[
              Da_v(p') Z_{wb}(p')=\delta_{vw}-\delta_{vb}.
\]
Differentiating the convolution with the scale held fixed is
legitimate by dominated convergence, using bounded difference
quotients and the almost everywhere formula. In a chart the
differentiation uses the vector at $p'$ with the same coordinate
components as $Z_{wb}(p)$. This differs from $Z_{wb}(p')$ by
$o(1)$ uniformly by continuity on the compact closed union just
described. The derivatives of $a_v$ are bounded. The partition
derivative terms contribute $O(\varepsilon q_v)$ since the sum
of the partition derivatives vanishes. The denominator in the
implicit derivative is $1+O(\varepsilon)$. This proves the estimate.

\smallskip\noindent\emph{The isotopy.}
Put
\[
 r_v=(1-s)a_v+s q_v,\qquad
 F_s(t)=t^{1-s}e^{-s/t}\quad(t>0),\qquad F_s(0)=0 ,
\]
and define
\[
        \Theta_s=\frac{(F_s(r_v))_{v\in V}}
                  {\bigl(\sum_v F_s(r_v)^2\bigr)^{1/2}}.
\]
The formulas depend continuously on $(p,s)$ including at zero,
since $0\le F_s(t)\le t$ for $0\le t\le1$. Support is preserved
and the final map is smooth and flat in the stated sense.
On each open simplex all the positive coordinates are smooth.
We prove that their normalized map is a local diffeomorphism
throughout the open simplex for all $s$ once $\varepsilon$ is
small enough.

Suppose otherwise, and take a sequence $\varepsilon\to0$ of
failures, with points $p$ and parameters $s$ allowed to vary.
After passage to a subsequence we may use a fixed simplex and
label its vertices $0,1,\ldots,k$ in nonincreasing order of the
$a_v(p)$, allowing ties. Take limits of the $a_v(p)/a_0(p)$.
Use target coordinates $\log((\Theta_s)_v/(\Theta_s)_0)$,
$1\le v\le k$, and source tangent basis $Z_{w0}$, $1\le w\le k$.
Dividing row $v$ by the strictly positive number
$\ell_s(r_v)=(1-s)/r_v+s/r_v^2$ gives the Jacobian up to
invertible row scaling in the form
\[
             M_{vw}=Dr_v Z_{w0}-R_v Dr_0 Z_{w0},
 \qquad R_v=\frac{\ell_s(r_0)}{\ell_s(r_v)}.
\]
The $R_v$ are uniformly bounded and tend to zero when
$a_v/a_0\to0$. Indeed each is a weighted average of $r_v/r_0$
and $(r_v/r_0)^2$ with nonnegative weights, and $r_v/a_v=1+O(\varepsilon)$
uniformly. Pass to a subsequence so all bounded entries and all
$R_v$ converge.

Let $1,\ldots,l$ be the initial block with nonzero limiting
ratios $a_v/a_0$, allowing $l=0$. For $v,w$ in this block, the tangential estimate gives
$Dr_v Z_{w0}=\delta_{vw}+o(1)$ and $Dr_0 Z_{w0}=-1+o(1)$.
Thus the leading block tends to $I+(\lim R_v)_v\mathbf{1}^t$,
of determinant $1+\sum_{v=1}^{l}\lim R_v>0$. For $v>l$ and
$w\le v$ the same estimate gives $Dr_v Z_{w0}=\delta_{vw}+o(1)$
by the ordering. In these rows the second term of $M$ tends
to zero by the uniform derivative bound. Thus the lower left
block tends to zero and the remaining diagonal block tends to
an upper triangular matrix with ones on the diagonal. The
limiting matrix is invertible, contradicting the failures.

The restriction to any open simplex is proper as a map to the
corresponding open simplex, since the extension to the closed
simplex preserves supports. A proper local diffeomorphism has
open and closed image and is a covering onto its image. Both
simplices are connected and the target is contractible, so the
map is a diffeomorphism. The assertion on vertices is immediate.
The resulting continuous bijections on the compact realization
are homeomorphisms. \end{proof}

\subsection{A regular level}
Choose smooth functions $f_i\colon X\to[0,1]$ with
$f_i^{-1}(e)=X_i^e$ for $e=0,1$, such that $f_i$ and $1-f_i$
are boundary defining functions at their respective facets.
Near $o$ use Klein coordinates centered at $o$ with the same
scale on all inward normal axes. Such functions are obtained by
a partition of unity in corner charts avoiding all nonincident
facets. In each chart take a small inward coordinate at $X_i^0$,
one minus such a coordinate at $X_i^1$, and $1/2$ if neither meets
the chart. Use only the designated chart near $o$. At a facet the
inward derivatives of the local defining functions stay positive
under averaging. In particular the incident differentials are
independent. By compactness and $f^{-1}(0)=\{o\}$, choose
$0<2\delta<1$ such that $|f|\le2\delta$ cuts out precisely the
Klein orthant sector of that radius. Take $2\delta$ small enough
for disjoint metric sectors as in \cite[\S7]{AOS}, so that the
links cut at $\delta$ have disjoint outer collars. The map
$f$ is auxiliary. The gluings use only the labeled faces of $X$,
so $f$ need not be the original Charney--Davis map.

Put $\Theta=\Theta_1$ from Lemma~\ref{cl:lem:angular}.
Attach $B\times[\delta,\infty)$ to $N_s$ by identifying
$(b,\delta)$ with $b$. Use a smooth collar to extend the radial
coordinate $R$ slightly into $N_s$. On this open manifold $U$ set
\[
 x_v=R\Theta(b)_v\quad(R\ge\delta),\qquad
 \lambda_i=\sum_{c(v)=i}x_v .
\]
Continue $x$ by the same formula on a short inner collar with $R>0$,
multiplying by a smooth cutoff in $[0,1]$ equal to one near the seam
and zero further inside, then extend by zero. Everywhere $x\ge0$,
$\supp x\in D$, and $|\lambda|=|x|$ since there is at most one
positive coordinate of each color. On $N_s$ we have $|x|\le\delta$.

In $U\times X\times\R^V$, with variables $(p,z,y)$, define $M_s$ by
\begin{equation}\label{cl:eq:level}
 \lambda_i(p)=f_i(z)\quad(1\le i\le n),\qquad
 x_v(p)+y_v^2=1\quad(v\in V).
\end{equation}
This is compact, since $|y_v|\le1$ and $R=|\lambda|\le\sqrt n$
on the outer collar.

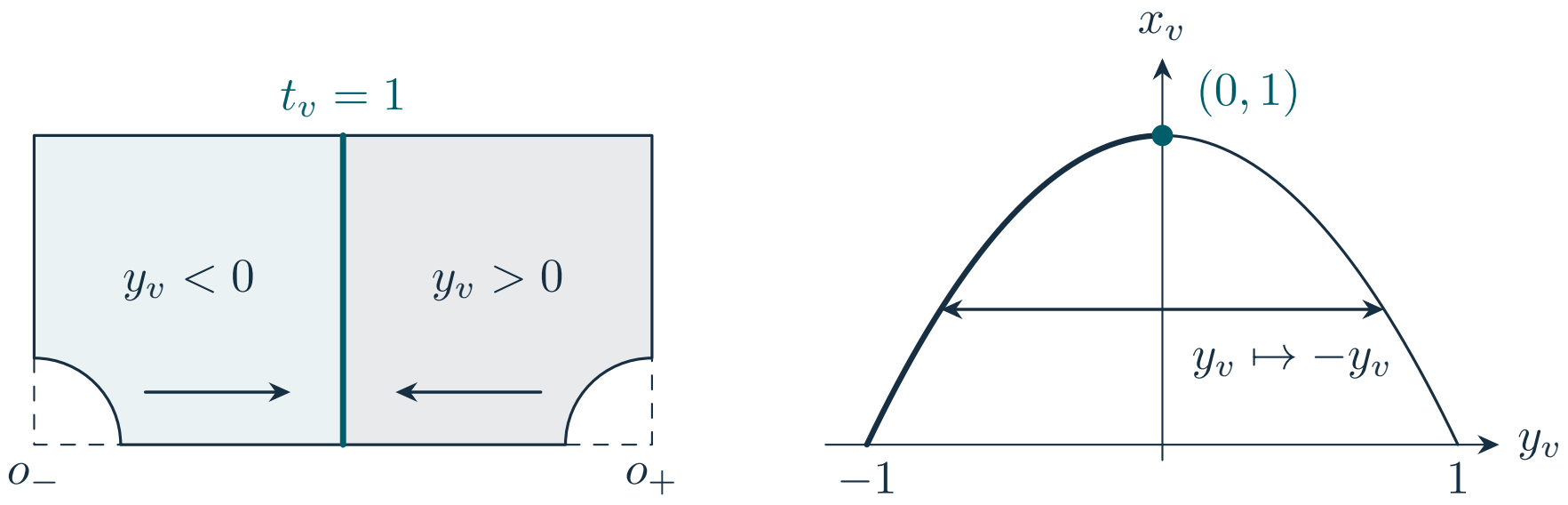
\begin{figure}[htb]
\centering
\begin{tikzpicture}[diagram]
 \begin{scope}[scale=2.3]
  \fill[figblue!8] (0,.28) arc (90:0:.28) -- (1,0) -- (1,1) -- (0,1) -- cycle;
  \fill[figink!10] (1,0) -- (1.72,0) arc (180:90:.28) -- (2,1) -- (1,1) -- cycle;
  \draw[thin,dashed] (0,.28) -- (0,0) -- (.28,0)
                       (1.72,0) -- (2,0) -- (2,.28);
  \draw[semithick] (0,.28) -- (0,1) -- (2,1) -- (2,.28)
           arc (90:180:.28) -- (.28,0) arc (0:90:.28);
  \draw[figblue,line width=1.3pt] (1,0) -- (1,1);
  \node[above,figblue] at (1,1) {$t_v=1$};
  \node at (.5,.53) {$y_v<0$};
  \node at (1.5,.53) {$y_v>0$};
  \node[below] at (0,0) {$o_-$};
  \node[below] at (2,0) {$o_+$};
  \draw[->] (.36,.17)--(.83,.17);
  \draw[->] (1.64,.17)--(1.17,.17);
 \end{scope}
 \begin{scope}[shift={(8.4,0)},x=2.20cm,y=2.3cm]
  \draw[->,thin] (-1.14,0) -- (1.14,0) node[right] {$y_v$};
  \draw[->,thin] (0,-.05) -- (0,1.25) node[above] {$x_v$};
  \draw[very thick,domain=-1:0,samples=40] plot (\x,{1-\x*\x});
  \draw[semithick,domain=0:1,samples=40] plot (\x,{1-\x*\x});
  \fill[figblue] (0,1) circle (2.25pt);
  \node[above right,figblue] at (.05,1) {$(0,1)$};
  \node[below] at (-1,0) {$-1$};
  \node[below] at (1,0) {$1$};
  \draw[<->] (-.75,.4375) -- (.75,.4375);
  \node[below] at (.44,.395) {$y_v\mapsto -y_v$};
 \end{scope}
\end{tikzpicture}
\caption{Two descriptions of a mirror. Left, two chambers meet
along $t_v=1$. The arrows indicate increasing $t_v$, and the arcs
mark the cuts at the two cone points. Right, in the smooth model
$x_v=1-y_v^2$, reflection interchanges points at the same height
and fixes the hypersurface $y_v=0$.}
\label{fig:mirror}
\end{figure}

Figure~\ref{fig:mirror} compares the two descriptions of a mirror.

\begin{lemma}\label{cl:lem:regular}
The equations~\eqref{cl:eq:level} have independent differentials
on $M_s$ and define a smooth manifold without boundary. The group
$E$ acts smoothly by changing the signs of $y$.
\end{lemma}
\begin{proof}
Near $z$ use the incident defining functions $f_i$ or $1-f_i$
as corner coordinates, completed by coordinates along the common
face. Indeed, in an initial corner chart each such function is its
inward coordinate times a smooth positive factor, by integration
in that coordinate. Extending the factors positively, the inverse
function theorem gives a change of charts preserving the orthant.
In the new coordinates extend the incident functions by their
coordinate formulas and the remaining $f_i$ smoothly with values
in $(0,1)$. Thus $0\le f_i\le1$ cuts out exactly the original
orthant in a small open Euclidean neighborhood. Every solution of the
extended equations has $0\le x_v\le1$, hence $0\le\lambda_i\le1$.
It therefore lies in the original orthant.

In a relation among the differentials, variation in $y_v$ eliminates
the coefficient of each second equation with $y_v\ne0$. Over $N_s$
this eliminates all second equations and $df$ is invertible.
Elsewhere put $I=\supp x$ and $H=\{v:x_v=1\}$. Along the product
of the radial interval and the open simplex of support $I$, the
$x_v$ for $v\in I$ are independent coordinates by
Lemma~\ref{cl:lem:angular}, with the others identically zero.
Varying $x_v$ for $v\in I\setminus H$ eliminates the first
coefficient of color $c(v)$. The surviving first equations
correspond precisely to the incident facets, namely the missing
colors and the colors of $H$. Variation in $z$ eliminates their
coefficients by independence of the conormals. Varying the $x_v$
for $v\in H$ finishes the proof of independence.

There are $n+|V|$ equations in ambient dimension $2n+|V|$.
The regular level theorem in the extended charts therefore
gives dimension $n$ and no boundary. Changes of charts are smooth by
restriction of local smooth extensions of the corner transitions.
At $y_v=0$ the ambient $y_v$-axis is tangent to the level, so the
vanishing $y_v$ are independent local coordinates there. Each single-coordinate
sign change is a reflection fixing its corresponding hypersurface.
\end{proof}

\begin{proof}[Proof of Proposition~\ref{smoothclosure}]
Fix a closed sign chamber. The equations determine $y$ from $p$.
Over $N_s$, $z$ is uniquely determined in the Klein chart and all
$|y_v|>0$, giving a smooth graph over $N_s$. On $R\ge\delta$,
$x$ identifies the collar with the nonnegative vectors of norm at
least $\delta$ supported on simplices. For each maximal simplex
$I$ the part with $\supp x\subset I$ is thus a copy of
$X\cap\{|f|\ge\delta\}$. Indeed, given $z$ there, take
$x_v=f_{c(v)}(z)$ for $v\in I$ and zero otherwise, recovering
$R=|x|$ and $b=\Theta^{-1}(x/|x|)$.

For maximal simplices $I,J$, the copies meet where $f_i=0$ for
each color missing from $I\cap J$, with empty intersection after
truncation if $I\cap J=\varnothing$. The same $z$ occurs on both
sides, so this identifies the entire truncated common face,
including all its components. Two sign chambers agree precisely
where $x_v=1$ for every sign $v$ on which they differ. In the
piece indexed by $I$ the locus $x_v=1$ is the whole facet
$X_{c(v)}^1$ if $v\in I$ and empty otherwise.
These are exactly the foldable gluings described above. The cut
$|f|=\delta$ is a metric sphere sector since rays through the Klein
center are geodesics and the scale is common. In link coordinates
the direction at $b\in B$ is $\Theta(b)$. Thus for the auxiliary
marking $j_1=\Theta^{-1}$ the piecewise identifications give
an $E$-equivariant continuous bijection from the compact glued
space $M_0(j_1)$ to $M_s$, hence a homeomorphism.
Each truncated piece is connected and meets the copy of $N_s$.
Indeed, $X$ is connected by \cite[Corollary~6.2]{CD}.
Removing the vertex leaves it connected since its punctured
sector is connected, and that sector retracts radially to the cut. All mirrors are
nonempty, so the sign chambers form a connected union.

To recover the given marking $j=\Theta_0^{-1}$, take disjoint
collars of the truncating links inside the truncated space,
away from all mirrors. Use the metric sectors with radii
between $\delta$ and $2\delta$ in the common Klein scale.
Denoting by $u$ the radial parameter measured from the cut,
define on each collar
\[
       (\xi,u)\longmapsto
       \bigl(\Theta_{\alpha(u)}\Theta_0^{-1}(\xi),u\bigr),
\]
where $\alpha$ decreases continuously from one at the cut to
zero near the other end. This is a homeomorphism by compactness
and slice-by-slice bijectivity. It preserves simplex supports.
Use the identity elsewhere, including on each copy of $N_s$.
On the cut $j_1\Theta_1\Theta_0^{-1}=j$, so the maps glue to
an equivariant homeomorphism $M_0(j)\to M_0(j_1)$. Composing
gives the first assertion.

For the last assertion, let $i\colon B\hookrightarrow N_s$ and
$h=j_0\circ j^{-1}$. Since $N_s$ is a $K(\pi,1)$, the automorphism
$i_*h_*i_*^{-1}$, with base-point paths understood, is realized by
a homotopy equivalence $F_0$ of $N_s$. The maps $F_0 i$ and $ih$
are homotopic by the same classification of maps into a $K(\pi,1)$.
The collar gives homotopy extension, so we can arrange $F|_B=h$
for $F\simeq F_0$. The identity on the truncated space and $F$ on
each copy of $N_s$ now agree on the attaching links since $hj=j_0$.
They give a homotopy equivalence $M_0(j)\to M_0(j_0)$ by homotopy
invariance of pushouts along the collared boundary inclusions.
\end{proof}

\begin{remark}[Stable tangent bundle]\label{cl:rem:tangent}
Let $\pi\colon X\to A_n$ be the map to the closed hyperbolic manifold
before cutting in \cite[Theorem~7.1]{AOS}. There are continuous
$E$-invariant maps $r\colon M_s\to N_s$ and $u\colon M_s\to A_n$,
respectively the identity in the marking and constant on the marked
copies, with an isomorphism of real $E$-vector bundles
\[
 TM_s\oplus\epsilon^{n+|V|}
 \cong r^*TN_s\oplus u^*TA_n\oplus(M_s\times\R^V_{\mathrm{sign}}).
\]
Here $\epsilon$ denotes a trivial line, and only the last summand
on the right carries a nontrivial fiber action, by coordinate signs.
Indeed, the invariant equations~\eqref{cl:eq:level} trivialize the
normal quotient equivariantly. Split the tangent sequence by an
averaged metric. The differential of $\pi$ gives $TX\cong\pi^*TA_n$
in the local orthant charts. Compose projection to $U$ with collar
retraction for $r$. For $u$ project to $X$, collapse $|f|\le\delta$
to $o$ by a radial cutoff supported in $|f|<2\delta$, and apply
$\pi$. Both modifications are homotopies on the corresponding
factors, so the identifications of pullbacks are equivariant.
Compare the trivial normal bundle in
\cite[Main Theorem Addendum, p.~2 of the preprint]{Ont} for smooth cubical inputs.
For foldable nonpositively curved smooth cube complexes,
Bustamante, Reyes, and Riolo~\cite[Lemma~2.7]{BRR} obtain stable
tangentiality when the uncut Charney--Davis manifold is stably
parallelizable. Here we retain the summand $u^*TA_n$ for the
particular piece chosen in \cite[Theorem~E]{AOS}.
\end{remark}

This construction uses an arbitrarily small corner of the fixed
piece. Thus $\mathrm{CD}_n$ and the exceptional set $S_n$ in
\cite[Theorem~E]{AOS} can be chosen before the primes and the seed.

\section{Homology growth and virtual nonfibering}\label{sec:application}

For a finite connected CW complex $X$ and a field $K$, the lower
homology growth of \cite[Section~2]{AOS} is
\[
 \underline{\beta}_i(X;K)
  = \sup_{X' \to X}\; \inf_{X'' \to X'}
    \frac{b_i(X'';K)}{\deg(X'' \to X)},
\]
where both ranges run over connected finite covers. For any connected finite cover
$Y \to X$ of degree~$a$, we have
$\underline{\beta}_i(Y;K) = a\,\underline{\beta}_i(X;K)$, with no
coprimality assumption between $a$ and $\operatorname{char} K$.
Indeed, in the outer supremum one may restrict to covers that factor
through $Y$, since every finite cover of $X$ has a common finite
refinement with $Y$. On each resulting tail, replacing degrees over
$X$ by degrees over $Y$ multiplies every normalized Betti number by $a$.

\begin{proof}[Proof of Theorem~\ref{manifold}]
Fix an odd integer $n = 2d+1 \ge 7$. Let $\mathrm{CD}_n$ and the finite
exceptional set of primes $S_n$ be given by \cite[Theorem~E]{AOS}. Now
let $P$ be any nonempty finite set of odd primes disjoint from $S_n$, and
set $r = \prod_{p \in P} p$. Since $r \ge 3$ is odd,
Theorem~\ref{mainseed} (applied with $k_0 = 7$) produces a finite
connected globally $7$-large simplicial complex $L=L_{d,r}$ of
dimension $d$. In particular, $L$ is flag-no-square and satisfies
\[
 H_d(L;\F_2) = 0, \qquad
 \widetilde{b}_d(L;\F_p) = b_d(L;\F_p) = 1 \quad \text{for all } p \in P.
\]

Let $|\partial K_L|$ denote the number of cubes in the union of the
mirrors of $K_L$, counting cubes of all dimensions. Form a graph
product $G_L$ of finite groups over $L^{(1)}$ whose vertex groups satisfy
\[
 m \coloneqq \min_v |G_v| > 2|\partial K_L|.
\]
Because $L$ is flag-no-square, $G_L$ is word-hyperbolic and acts
properly and cocompactly on a $\CAT(0)$ cube complex, making it
virtually special~\cite[Sections~5 and~8]{AOS}.

By Theorem~\ref{sc:thm:thick}, there exist a torsion-free finite-index
subgroup $\Gamma \le G_L$ and a compact smooth aspherical $n$-manifold
$N_s$ with connected boundary such that $\pi_1 N_s \cong \Gamma$ and
$\pi_1(\partial N_s) \xrightarrow{\cong} \pi_1 N_s$. Set
$t=[G_L:\Gamma]$. For each finite-index subgroup $\Gamma'\le\Gamma$
we have $[G_L:\Gamma']=t[\Gamma:\Gamma']$. Apply
\cite[Theorem~5.1]{AOS} directly to $\Gamma'$ in degree $d+1$.
Since $\widetilde{b}_d(L;\F_p)=1$ for every $p\in P$, this gives
simultaneously for all those primes
\[
 \frac{b_{d+1}(\Gamma';\F_p)}{[\Gamma:\Gamma']}
 \ge t\left(1 - \frac{2|\partial K_L|}{m}\right) > 0.
\]
Hence $\underline{\beta}_{d+1}(N_s;\F_p) > 0$ simultaneously for all
$p \in P$.

Choose a finite smooth triangulation $T$ of $\partial N_s$, put
$D=bT$, and use the marking $j$ of Proposition~\ref{smoothclosure}
for the AOS closure with the fixed piece $\mathrm{CD}_n$.
Write $M_0=M_0(j)$.

By \cite[Theorems~D and~E]{AOS}, the resulting closed
aspherical $n$-manifold $M_0$ has a word-hyperbolic, virtually
special fundamental group and satisfies
\[
 \underline{\beta}_{d+1}(M_0;\F_p) \ge \underline{\beta}_{d+1}(N_s;\F_p) > 0
 \qquad \text{for all } p \in P,
\]
since $d+1 > n/2$ and $P \cap S_n = \varnothing$. By Proposition~\ref{smoothclosure}, $M_0$ is homeomorphic to a closed
smooth $n$-manifold $M_s$. This homeomorphism lifts to corresponding
finite covers, so $M_s$ is aspherical and has the same homology-growth
invariants as $M_0$.

Choose a finite-index subgroup of $\pi_1 M_s$ realized by a
compact special cube complex admitting a local isometry to a
Salvetti complex, passing to a further finite cover if necessary
\cite{HW}. Intersect it with the orientation subgroup and take the
corresponding connected cover $M\to M_s$. Finite covers preserve
the local isometry property. Thus $M$ is closed, connected,
orientable, smooth, and aspherical, and $G=\pi_1M$ is special
and word-hyperbolic. Finite-index multiplicativity and
Poincar\'e duality on every orientable finite cover give
\[
 \underline{\beta}_d(M;\F_p) = \underline{\beta}_{d+1}(M;\F_p) > 0
 \qquad \text{for all } p \in P.
\]
The local isometry to a Salvetti complex embeds $G$ in a
right-angled Artin group. Thus $G$ is residually torsion-free
nilpotent~\cite[Remark~7]{AOS}.
By \cite[Corollary~4.1]{AOS}, for each $p\in P$ the lower growth
is an integer and equals the infimum over all connected finite
covers. In particular,
\[
 q_p \coloneqq \underline{\beta}_d(M;\F_p)
      = \inf_{M' \to M} \frac{b_d(M';\F_p)}{\deg(M' \to M)}
      \in \Z_{>0}.
\]
Because every connected finite cover $M' \to M$ is orientable, Poincar\'e
duality implies
\[
 b_d(M';\F_p) = b_{d+1}(M';\F_p)
 \ge q_p \deg(M' \to M) \ge \deg(M' \to M)
 \qquad \text{for all } p \in P.
\]

Now suppose that a finite-index subgroup $H \le G$ admits an epimorphism
$\chi \colon H \twoheadrightarrow \Z$ whose kernel $K = \ker\chi$ is of
type $\FP_d(\F_p)$ for some $p \in P$. Choose $t \in H$ with $\chi(t) = 1$,
let $\phi \in \operatorname{Aut}(K)$ be conjugation $\phi(x) = t x t^{-1}$,
and set $H_m = \chi^{-1}(m\Z) = K \rtimes_{\phi^m} \Z$ for $m \ge 1$.
Since $\hd(\Z) = 1$, the Lyndon--Hochschild--Serre spectral sequence of
the extension $1 \to K \to H_m \to \Z \to 1$ reduces to the short exact
sequence
\begin{multline*}
 0 \longrightarrow \coker\bigl(\phi_*^m - 1 \colon H_d(K;\F_p) \to H_d(K;\F_p)\bigr)
   \longrightarrow H_d(H_m;\F_p) \\
   \longrightarrow \ker\bigl(\phi_*^m - 1 \colon H_{d-1}(K;\F_p) \to H_{d-1}(K;\F_p)\bigr)
   \longrightarrow 0.
\end{multline*}
Because $K$ is of type $\FP_d(\F_p)$, the $\F_p$-vector spaces
$H_d(K;\F_p)$ and $H_{d-1}(K;\F_p)$ are finite-dimensional, so
\[
 b_d(H_m;\F_p) \le b_d(K;\F_p) + b_{d-1}(K;\F_p) < \infty
\]
for all $m \ge 1$. On the other hand, asphericity of $M$ identifies
$H_d(H_m;\F_p)$ with $H_d(M_m;\F_p)$, where $M_m \to M$ is the connected
finite cover corresponding to $H_m$, of degree $[G:H_m] = m[G:H]$. The
linear lower bound above therefore gives $b_d(H_m;\F_p) \ge m[G:H]$, a
contradiction for sufficiently large~$m$.

Finally, any projective $\Z K$-resolution of $\Z$ is split exact as an
augmented complex of abelian groups, so tensoring with $\F_p$ preserves
exactness, projectivity, and finite generation over the group ring. Thus
type $\FP_d(\Z)$ implies type $\FP_d(\F_p)$. Consequently, no such kernel
$K$ is of type $\FP_d(\Z)$, $\FP_\infty(\Z)$, or $\typeF$.

Suppose that $M$ virtually fibers over the circle. Fix a bundle
projection $M'\to S^1$ on a connected finite cover $M'\to M$.
Even if we allowed disconnected covers, each component would
surject onto $S^1$ by path lifting and would itself be a bundle,
since over a trivializing interval it is the product of that
interval with a union of fiber components.
A fiber $F$ is a retract of the
inverse image $U$ of a trivializing open interval. In a sufficiently
fine triangulation of $M'$, the closed simplices meeting $F$
form, together with their faces, a finite subcomplex contained in
$U$. Thus $F$ is a retract of a finite polyhedron. It has finitely
many components, each with finite-dimensional homology over $\F_p$.
The image of the bundle homomorphism has finite index in $\Z$
by the homotopy sequence. Identifying that image with $\Z$ gives
an epimorphism whose kernel is the fundamental group of a fiber
component. The same sequence makes this component aspherical,
so its CW approximation is a classifying space for the kernel
and has the same homology as the component. The two kernel Betti
numbers above are therefore finite, giving the same contradiction.
\end{proof}

\begin{theorem}\label{thm:qi}
Fix $n=2d+1\ge7$ and a nonempty finite set $P$ of odd primes
disjoint from $S_n$. Among the manifolds of Theorem~\ref{manifold}
for these $n$ and $P$, the conformal dimensions of the Gromov
boundaries of the fundamental groups are unbounded. In particular,
one can choose a sequence of such manifolds with pairwise
non-quasi-isometric fundamental groups. No two groups in the
sequence are abstractly commensurable, and no two manifolds in it
have a common finite cover.
\end{theorem}

\begin{proof}
We use the induced-cycle argument of \cite[proof of Theorem~3.1]{CDSS}
and the retraction in \cite[Theorem~D(1)]{AOS}.

We equip Gromov boundaries with visual metrics and use the ordinary
Pansu conformal dimension
\[
 \operatorname{ConfDim}(X)
 \coloneqq \inf\{\dim_H Y : Y \text{ is quasisymmetrically homeomorphic to } X\}.
\]
For Cayley graphs of word-hyperbolic groups, a quasi-isometry induces
a quasisymmetric boundary homeomorphism for visual metrics based at
vertices~\cite[Theorem~5.2.17(2)]{BuyaloSchroeder}. Thus boundary
conformal dimension is a quasi-isometry invariant. It is also monotone
under quasisymmetric embeddings. If $A$ embeds quasisymmetrically in
$X$, then any quasisymmetric image
of $X$ contains a quasisymmetric image of $A$, whose Hausdorff dimension
is no larger than that of the ambient image.

Fix $L = L_{d,r}$ (with $r = \prod_{p \in P} p$ and $k_0 = 7$) as in the
proof of Theorem~\ref{manifold}. Since $L$ is aspherical and
$H_d(L;\F_p) \cong \F_p \ne 0$ for any $p \in P$, we have $\pi_1 L \ne 1$.
Choose a shortest edge loop $\gamma$ in $L^{(1)}$ that is not
null-homotopic in $L$. A repeated vertex or a chord would split
$\gamma$ into two shorter loops. If both were null-homotopic in
$L$, $\gamma$ would be as well. Thus $\gamma$ is an induced cycle $C_k$.
Every triangle bounds a simplex in $L$ by flagness, and global
$7$-largeness now gives $k\ge7$.
We keep this cycle, and hence~$k$, fixed while varying~$m$.

For each integer $m > \max\{2|\partial K_L|,\, 2\}$, form the graph
product $G_L(m)$ over $L^{(1)}$ with all vertex groups isomorphic to
$\Z/m$, and let $M_m$ be the closed connected orientable smooth
aspherical $n$-manifold produced by the proof of Theorem~\ref{manifold}
from $G_L(m)$. Because $C_k$ is an induced subgraph of $L^{(1)}$, sending all
vertex groups outside $C_k$ to~$1$ defines a retraction
$G_L(m) \twoheadrightarrow G_{C_k}(m)$, so $G_{C_k}(m) \hookrightarrow G_L(m)$
is a quasi-isometric embedding. Passing to the finite-index subgroup
$\Gamma_m \le G_L(m)$ of Theorem~\ref{sc:thm:thick}, set
$H_m = \Gamma_m \cap G_{C_k}(m)$. This subgroup has finite index in
$G_{C_k}(m)$ and embeds quasi-isometrically into
$\Gamma_m = \pi_1 N_s$. By
\cite[Theorem~D(1)]{AOS}, $N_s$ is a retract of the closed AOS output
$M_0$, so $\Gamma_m$ is a retract of $\pi_1 M_0$ and hence embeds
quasi-isometrically into $A_m \coloneqq \pi_1 M_0$.

Use the homeomorphism $M_s \to M_0$ and the finite cover
$M_m \to M_s$ to identify $J_m \coloneqq \pi_1 M_m$ with a finite-index
subgroup of~$A_m$. Viewing $H_m$ as a subgroup of $A_m$ via the
inclusions above, put $H'_m = H_m \cap J_m$. Then $H'_m$ has finite
index in $H_m$, and hence in $G_{C_k}(m)$, and its inclusion in $J_m$
is a quasi-isometric embedding. Applied to this embedding,
\cite[Theorem~5.2.17(2)]{BuyaloSchroeder} gives a quasisymmetric
embedding of visual boundaries. The finite-index inclusion
$H'_m\hookrightarrow G_{C_k}(m)$ is coarsely onto, so its boundary
map is a quasisymmetric homeomorphism. We obtain
\[
 \partial_\infty G_{C_k}(m)
 \cong_{\mathrm{qs}} \partial_\infty H'_m
 \hookrightarrow_{\mathrm{qs}} \partial_\infty J_m.
\]

The graph product $G_{C_k}(m)$ acts properly, cocompactly, and simply
transitively on the chambers of Bourdon's right-angled hyperbolic
building $I_{k,m}$ by the one-polygon construction described by
Bourdon~\cite[\S2.1]{Bourdon97} and recalled by Futer and Thomas
\cite[Example~7.2 in the preprint]{FT}. The edge groups are cyclic
of order $m$, adjacent edge groups commute at each vertex, and the
face group is trivial. The orbit map to $I_{k,m}$ is a quasi-isometry
by the \v{S}varc--Milnor lemma. It therefore induces a quasisymmetric
homeomorphism of visual boundaries by the same boundary theorem.
The chambers are right-angled hyperbolic $k$-gons, each panel
lies in exactly $m$ chambers, and each vertex link is $K_{m,m}$. Thus
the thickness parameter is $m$, with $m-1$ choices of another chamber
across a panel. Since $k \ge 7$ and $m \ge 3$,
\cite[Theorem~1.1]{Bourdon97} and the boundary embedding above give
\begin{align*}
 Q(k,m)
   &\coloneqq 1 + \frac{\log(m - 1)}{\operatorname{arccosh}\bigl((k - 2)/2\bigr)} \\
   &= \operatorname{ConfDim}(\partial_\infty I_{k,m})
   \le \operatorname{ConfDim}\bigl(\partial_\infty(\pi_1 M_m)\bigr)
   < \infty,
\end{align*}
where finiteness follows from the finite Hausdorff dimension of visual
boundaries of word-hyperbolic groups~\cite{MT}. Indeed, for a fixed
finite generating set there are at most $C^j$ geodesic prefixes of
length $j$ based at the identity. The endpoints of rays sharing
such a prefix have diameter at most $A e^{-\epsilon j}$ in a visual
metric with parameter $\epsilon>0$. These covers give a Hausdorff
dimension bound of $\log C/\epsilon$.
For fixed $k$, the lower bound $Q(k,m)$ tends to infinity with~$m$.
After choosing $m_j$, choose $m_{j+1}>m_j$ large enough that
\[
 Q(k,m_{j+1}) >
 \operatorname{ConfDim}\bigl(\partial_\infty(\pi_1 M_{m_j})\bigr).
\]
The actual boundary conformal dimensions along this subsequence are
therefore strictly increasing, so the groups $\pi_1 M_{m_j}$ are pairwise
non-quasi-isometric. Abstractly commensurable finitely generated groups
are quasi-isometric, and a common finite cover of two manifolds would
make their fundamental groups abstractly commensurable.
Finally, we may discard finitely many terms to make all boundary
conformal dimensions greater than $n-1$. The round metric on
$\partial_\infty\mathbb{H}^n$ is visual up to scaling and has
Hausdorff dimension $n-1$, so none of the remaining groups is
quasi-isometric to $\mathbb{H}^n$.
\end{proof}

\section{Kernels of virtual epimorphisms}\label{sec:fields}

We now combine Theorem~\ref{manifold} with the vanishing theorem of
Choi~\cite{Choi} and the simultaneous fibering criterion of Fisher,
Italiano, and Kielak~\cite{FIK}. The preceding proofs, including
those of Theorems~\ref{manifold}, \ref{mainseed}, and~\ref{thm:qi},
are independent of both preprints.

For a field $k$ we use the homological convention of
\cite[Definition~2.6]{FIK}. A group $K$ is an orientable
Poincar\'e duality group of dimension $s$ over $k$ if the trivial
$kK$-module $k$ has a finite resolution by finitely generated
projective modules and $H^i(K;kK)$ vanishes for $i\ne s$, with
$H^s(K;kK)\cong k$ carrying the trivial action.

\begin{maincorollary}\label{corr:fields}
Let $M$, $d$, and $P$ be as in Theorem~\ref{manifold}. There exist
a finite-index subgroup $H\le\pi_1M$ and an epimorphism
$\chi\colon H\twoheadrightarrow\Z$ whose kernel $K$ is an orientable
Poincar\'e duality group of dimension $2d$ over both $\Q$ and $\F_2$.
For every $p\in P$, this same kernel fails to have type $\FP_d(\F_p)$.
In particular, $\pi_1M$ virtually fibers algebraically, although
$M$ does not virtually fiber over the circle.
\end{maincorollary}

\begin{proof}
Put $n=2d+1$. By specialness and \cite{HW}, some finite-index
subgroup $G_0\le\pi_1M$ embeds in a right-angled Artin group $A$.
Identify $G_0$ with its image. By \cite[Corollary~2.3]{Agol08},
$A$ is virtually RFRS. Choose an RFRS subgroup $A_0$ of finite
index in $A$. Then $G=G_0\cap A_0$ has finite index in $\pi_1M$
and is RFRS, by intersecting the defining chain for $A_0$ with $G$.

Let $X$ be a finite smooth triangulation of the corresponding cover
of $M$. It is a $K(G,1)$, and Poincar\'e duality holds on $X$ with
all local coefficients. Thus $G$ is an orientable Poincar\'e duality
group of dimension $n$ over each field in $\mathcal K=\{\Q,\F_2\}$.
Indeed, the cellular chains of the universal cover give a finite free
resolution, and duality identifies $H^i(G;kG)$ with
$H_{n-i}(\widetilde X;k)$ with its deck action.

Write $\mathcal D_{kG}$ for the Hughes-free division ring of $kG$.
In the notation of \cite[Definition~2.11]{FIK}, we claim that
\[
 \beta_i^{(2)}(G;k)
   =\dim_{\mathcal D_{kG}}H_i(G;\mathcal D_{kG})=0
 \qquad (i\ge0,\ k\in\mathcal K).
\]
For $k=\Q$ this is the ordinary $\ell^2$-Betti number, which
vanishes by \cite[Theorem~1.1]{Choi} since $2i\ne n$.
For $k=\F_2$, \cite[Proposition~4.5]{Choi} gives vanishing of
the homology with division ring coefficients directly.
Here we use $X\simeq BG$ and the uniqueness of the Hughes-free
division ring over $kG$~\cite[\S2.9]{FIK}. Both
\cite[\S2.1]{FIK} and \cite[\S2]{Choi} use the right action
$x\cdot g=g^{-1}x$ associated to the left module. For comparison
with ordinary right multiplication, the anti-involution of
\cite[Lemma~4.1]{Choi} satisfies $(xg)^*=g^{-1}x^*$ and
interchanges left and right vector spaces of the same dimension.

Apply \cite[Theorem~5.7, (2)$\Rightarrow$(1)]{FIK} to
$(G,\varnothing)$ and $\mathcal K$. The empty peripheral tuple
is allowed by \cite[Definition~2.8]{FIK}, and $\mathcal K$ is
a small set of fields in the sense of \cite[Definition~5.2]{FIK}
because it is finite. Applying the criterion once to the two
fields gives a single $H\le G$ of finite index and a single
epimorphism with the asserted duality over both fields.
Its kernel is finitely generated since it has type $\FP_1(\Q)$.
As $[\,\pi_1M:H\,]=[\,\pi_1M:G\,][G:H]$ is finite,
Theorem~\ref{manifold} applies to this same epimorphism and gives
the failure of $\FP_d(\F_p)$ for every $p\in P$.
\end{proof}

\section*{Acknowledgments}
The first author thanks Dawid Kielak for his supervision and guidance.

\section*{Methods and use of AI}
OpenAI ChatGPT was used to develop and check the mathematical
arguments. Google Gemini was used for language polishing. The authors take full responsibility for
the accuracy and integrity of the paper.

\raggedbottom

\end{document}